\documentclass[pdflatex,sn-mathphys,Numbered]{sn-jnl}

\usepackage{graphicx}%
\usepackage{multirow}%
\usepackage{amsmath,amssymb,amsfonts,booktabs}%
\usepackage{amsthm}%
\usepackage{mathrsfs}%
\usepackage[title]{appendix}%
\usepackage{xcolor}%
\usepackage{textcomp}%
\usepackage{manyfoot}%
\usepackage{booktabs}%
\usepackage{algorithm}%
\usepackage{algorithmicx}%
\usepackage{algpseudocode}%
\usepackage{listings}%
\usepackage{tikz}
\usepackage{pgfplots}
\usepackage{caption}
\pgfplotsset{compat=1.18}
\renewcommand{\tablename}{Tab.}

\theoremstyle{thmstyleone}%
\newtheorem{theorem}{Theorem}[section] 
\newtheorem{proposition}[theorem]{Proposition} %

\theoremstyle{thmstyletwo}%
\newtheorem{remark}{Remark}[section] %

\theoremstyle{thmstylethree}%
\newtheorem{definition}{Definition}[section] %

\theoremstyle{thmstylefour}%
\newtheorem{lemma}{Lemma}[section] %
\numberwithin{equation}{section} 

\begin{document}
	
	\title[Article Title]{Dynamical intricacy and average sample complexity of free semigroup actions}
	
	
	\author[1]{\fnm{Jinna} \sur{Huang}}\email{huangjinna63@gmail.com}
	
	\author[2]{\fnm{Zubiao} \sur{Xiao}}\email{xzb2020@fzu.edu.cn}
	
	\author*[3]{\fnm{Yun} \sur{Zhao}}\email{zhaoyun@suda.edu.cn}
	
	\affil[1]{\orgdiv{Department of Mathematical Sciences},
		\orgname{Soochow University},
		\orgaddress{\city{Suzhou}, \postcode{215006},
			\state{Jiangsu}, \country{China}}}
	
	\affil[2]{\orgdiv{School of Mathematics and Statistics},
		\orgname{Fuzhou University},
		\orgaddress{\city{Fuzhou}, \postcode{350116},
			\state{Fujian}, \country{China}}}
	
	\affil[3]{\orgdiv{Center for Dynamical Systems and Differential Equations,
			School of Mathematical Sciences},
		\orgname{Soochow University},
		\orgaddress{\city{Suzhou}, \postcode{215006},
			\state{Jiangsu}, \country{China}}}

	
	\abstract{In this paper, we introduce dynamical intricacy and average sample complexity of free semigroup actions on compact metric spaces. We prove that the corresponding limits are well defined and show that the suprema of the resulting quantities over open covers are equal to the topological entropy of free semigroup actions. We also give equivalent formulations by spanning and separated sets. Finally, we introduce non-linear pressure of average sample complexity and establish several of its properties.}

	\keywords{topological entropy, free semigroup, average sample complexity, intricacy}
	
	
	\pacs[MSC Classification]{37B40, 37D35, 37A35}
	
	\maketitle
	
	\section{Introduction}
	\label{sec:introduction}
	
	The notion of \textit{neural complexity} was introduced by Tononi et al. \cite{tononi1994measure} to describe the interaction between functional segregation and integration in the brain. Mutual information is central to the definition of neural complexity. Let \(X\) be a random variable taking values in a finite set \(E\). Its entropy is defined by
	\[
	H(X):=-\sum_{x\in E}P_X(x)\log P_X(x),
	\]
	where \(P_X(x):=P(X=x)\) and \(0\log0:=0\). If \(X\) and \(Y\) are two random variables on the same probability space, their \textit{mutual information} is
	\[
	I(X;Y):=H(X)+H(Y)-H(X,Y),
	\]
	which measures the dependence between \(X\) and \(Y\).
	
	For a finite family of random variables \(\mathcal X=(X_i)_{i\in A}\), Tononi et al. considered the \textit{average mutual information} between the subsystem \(S\subset A\) and its complement \(S^c=A\setminus S\). This quantity is high when the system is far from both regularity and disorder. Buzzi and Zambotti \cite{buzzi2012approximate,buzzi2012mean} generalized neural complexity within a mathematical framework based on entropy and mutual information. They showed that the neural complexity belongs to a class of mutual information functionals characterized by exchangeability and weak additivity, called \textit{intricacies}.
	
	For \(n\in\mathbb{N}\), let \(n^*\) be the set \(\{0,1,\cdots,n-1\}\), \(S=\{s_0,s_1,\cdots,s_{|S|-1}\}\) a subset of \(n^*\), and \(S^c=n^*\backslash S\). \textit{A system of coefficients} is defined to be a family of real numbers \(\{c^n_S:n\in\mathbb{N},S\subset n^*\}\) satisfying \(c^n_S\geq0\), \(\sum_{S\subset n^*}c^n_S=1\), and \(c^n_S=c^n_{S^c}\), for all \(n\in\mathbb{N}\) and \(S\subset n^*\).
	A probability measure \(\lambda\) on \([0,1]\) is called \textit{symmetric} if
	\[
	\int_{[0,1]}f(x)\lambda(dx)=\int_{[0,1]}f(1-x)\lambda(dx)
	\]
	for every bounded measurable function \(f\) on \([0,1]\). Buzzi and Zambotti showed that the corresponding mutual information functional is an intricacy if and only if there exists a symmetric probability measure \(\lambda_c\) on \([0,1]\) such that
	\[
	c^n_S=\int_{[0,1]}x^{|S|}(1-x)^{n-|S|}\lambda_c(dx)
	\]
	for all \(n\in\mathbb N\) and \(S\subset n^*\). In this paper, we use the system of coefficients of this integral form and assume that \(\lambda_c(\{0,1\})=0\).
	
	Petersen and Wilson \cite{petersen2018dynamical} introduced this idea into topological dynamical systems. For a topological dynamical system \((X,T)\) and a finite open cover \(\mathcal U\), they considered
	\(
	\mathcal U_S=\bigvee_{i\in S}T^{-i}\mathcal U
	\)
	and defined \textit{topological average sample complexity and topological intricacy}. One of their main results is that the supremum of each of these quantities over all open covers equals the classical topological entropy. In \cite{li2021dynamical}, Li et al. extended these notions to amenable group actions. They used quasitilings of amenable groups to identify the corresponding suprema over finite open covers and finite partitions with topological entropy and measure-theoretic entropy, respectively. Xiao et al. \cite{xiao2024pressure} studied the pressure of intricacy and average sample complexity for amenable group actions.
	
	The entropy theory of free semigroup actions has been studied from several viewpoints. Bufetov \cite{bufetov1999topological} introduced a notion of \textit{topological entropy} of free semigroup actions and related it to the fiber entropy of an associated skew-product transformation. Tang et al. \cite{tang2018properties} studied further properties of this entropy, including formulations by open covers and relations with skew-products. These works show that the theories of entropy of free semigroup actions retain many features of the classical theory.
	
	Ruelle \cite{ruelle1982repellers,ruelle1973statistical} introduced \textit{topological pressure for additive potentials} in dynamical systems, first in the setting of expansive maps on compact metric spaces, and established the corresponding variational principle. Walters \cite{walters1982introduction} later extended this notion to general continuous maps on compact metric spaces. Bowen \cite{bowen1975equilibrium,bowen1979hausdorff} used topological pressure as a fundamental tool in the study of equilibrium states and dimension theory. Lin et al. \cite{lin2018measure} introduced \textit{topological pressure and measure-theoretic entropy} of free semigroup actions and related these quantities to the associated skew-product transformation. More recently, Buzzi et al. \cite{buzzi2023nonlinear} introduced \textit{non-linear thermodynamic formalism} by replacing the linear dependence on normalized Birkhoff sums with a non-linear function. Barreira et al. \cite{barreira2022higher} developed a \textit{higher-dimensional} version of this theory. These developments motivate the study of non-linear pressure for average sample complexity of free semigroup actions.
	
	This line of research naturally raises the question of whether the constructions of intricacy and average sample complexity can be adapted to other dynamical settings and to related pressure-type quantities. Motivated by this question, we study intricacy and average sample complexity of free semigroup actions.  This also motivates the introduction of non-linear pressure versions of average sample complexity of free semigroup actions.
	
	We now describe the main results of the paper. Let \(X\) be a compact metric space and \(\mathcal{F}=\{f_0,\dots,f_{m-1}\}\) a family of continuous surjective maps on \(X\). Let $\mathcal U$ be a finite open cover of $X$. For \(n\in\mathbb{N}\), \(w\in \mathbb{F}_m^+\) with \(|w|=n\) and \(S\subset n^*\), define
	\[
	\mathcal U_{w,S}:=\bigvee_{i\in S}f_{\overline{w(i)}}^{-1}\mathcal U,
	\]
	where the notation is introduced in Section \ref{sec2}, and set \(\mathcal{U}_{w,\emptyset} =\{X\}\). Set
	\[
	\mathcal N(\mathcal U_S,n,\mathcal F)
	=\frac{1}{m^n}\sum_{|w|=n}\mathcal N(\mathcal U_{w,S},\mathcal F).
	\]
	Using a system of coefficients \(c_S^n\) satisfying the assumptions above, we define the topological average sample complexity function by
	\[
	\operatorname{Asc}(\mathcal U,n,\mathcal F)
	=\frac{1}{n}\sum_{S\subset n^*}c_S^n\log\mathcal N(\mathcal U_S,n,\mathcal F),
	\]
	and the topological intricacy function by
	\[
	\operatorname{Int}(\mathcal U,n,\mathcal F)
	=\frac{1}{n}\sum_{S\subset n^*}c_S^n
	\log\left(
	\frac{\mathcal N(\mathcal U_S,n,\mathcal F)\mathcal N(\mathcal U_{n^*\setminus S},n,\mathcal F)}
	{\mathcal N(\mathcal U_{n^*},n,\mathcal F)}
	\right).
	\]
	We prove that the corresponding limits exist and satisfy
	\[
	\operatorname{Int}(\mathcal U,\mathcal F)
	=2\operatorname{Asc}(\mathcal U,\mathcal F)-h_{\mathrm{top}}(\mathcal U,\mathcal F).
	\]
	Defining \(\operatorname{Asc}(\mathcal F)\) and \(\operatorname{Int}(\mathcal F)\) as the suprema of the corresponding quantities over all finite open covers, we obtain
	\[
	\operatorname{Asc}(\mathcal F)=h_{\mathrm{top}}(\mathcal F)\text{, }
	\operatorname{Int}(\mathcal F)=h_{\mathrm{top}}(\mathcal F).
	\]
	We also establish equivalent formulations of these quantities by spanning and separated sets.
	
	In the final part, we introduce non-linear pressure of average sample complexity. Let \(\varphi\in C(X,\mathbb R)\), and let \(F:\mathbb R\to\mathbb R\) be a convex continuous function. For \(w\in \mathbb{F}_m^+\) with \(|w|=n\) and \(S\subset n^*\), set
	\[
	(S_{w,S}\varphi)(x)=\sum_{i\in S}\varphi(f_{\overline{w(i)}}x).
	\]
	For \(S\neq \emptyset\), the exponential weight in the pressure sums is
	\[
	\exp\left(|S|F\left(\frac{(S_{w,S}\varphi)(x)}{|S|}\right)\right).
	\]
	For \(S= \emptyset\), the weight is defined to be 1. We define open-cover, spanning-set and separated-set versions of the corresponding non-linear pressure of average sample complexity, prove comparison results for these definitions, and establish their equivalence.
	
	The paper is organized as follows. In Section \ref{sec2}, we recall the necessary preliminaries on free semigroup actions, topological entropy and non-linear pressure. In Section \ref{sec3}, we introduce topological intricacy and average sample complexity of free semigroup actions and study their relationship with topological entropy. We give equivalent formulations by spanning and separated sets. We also study the measure-theoretic intricacy and average sample complexity. In Section \ref{sec:nonlinear-pressure}, we define non-linear pressure of average sample complexity of free semigroup actions and discuss the relationships among the corresponding pressure quantities.

	\section{Preliminaries}\label{sec2}
	\subsection{Free semigroups}
	\label{subsec:free-semigroups}
	In this subsection, we recall some results on the entropy of free semigroup actions.
	
	Denote by $\mathbb{F}_m^+$ the set of all finite words over the alphabet $\{0, 1, \dots, m - 1\}$, including the empty word \(e\). For any $w \in \mathbb{F}_m^+$, $|w|$ denotes the length of $w$, that is, the number of symbols in $w$; in particular, \(|e|=0\).  If $w, w' \in \mathbb{F}_m^+$, then $ww'$ denotes the word obtained by writing $w'$ to the right of $w$. Obviously, $\mathbb{F}_m^+$ with respect to this law of composition is a free semigroup with $m$ generators. We write $w \le w'$ if there exists a word $w'' \in \mathbb{F}_m^+$ such that $w' = w''w$. For \(w = w_0 \dots w_{n-1} \in \mathbb{F}_m^+\) with \(n\in\mathbb{N}\), denote \(\overline{w} = w_{n-1} \dots w_0\), and set \(\bar{e}=e\).
	
	Denote by $\Sigma_m$ the set of all two-sided infinite sequences of symbols $0, 1, \dots, m - 1$, that is,
	\[
	\Sigma_m=\{\omega=(\ldots,\omega_{-1},\omega_0,\omega_1,\ldots):\omega_i\in\{0,1,\ldots,m-1\}\ \text{for all }i\in\mathbb Z\}.
	\]
	We introduce a metric on $\Sigma_m$ by setting
	\[
	d(\omega, \omega') = 1/2^k, \text{ where } k = \inf \{ |n| : \omega_n \neq \omega'_n \}.
	\]
	
	Obviously, $\Sigma_m$ is compact with respect to this metric. Recall that the Bernoulli shift $\sigma_m : \Sigma_m \to \Sigma_m$ is a homeomorphism given by
	\[
	(\sigma_m \omega)_i = \omega_{i+1}.
	\]
	Assume that $\omega \in \Sigma_m$, $w \in \mathbb{F}_m^+$, $a, b\in\mathbb{Z}$ with $a \le b$. We write $\omega|_{[a,b]} = w$ if $w = \omega_a \omega_{a+1} \cdots\omega_b$.

	Let $(X,d)$ be a compact metric space. Let $\mathcal F=\{f_0,f_1,\dots,f_{m-1}\}$ be the family of continuous surjective maps corresponding to the generators, and set $f_e=\operatorname{id}_X$.
	
	Let $w = w_0 w_1 \dots w_{n-1} \in \mathbb{F}_m^+$, where $w_i \in\{ 0, 1, \dots, m - 1\}$ for all $i = 0, \dots, n-1$. Let $f_w = f_{w_0}\circ   f_{w_1}\circ   \dots \circ  f_{w_{n-1}}$. Then $f_{ww'} = f_w \circ f_{w'}$. For $0\le i\le n-1$, write $w(i)=w_0\dots w_{i}$.
	
	For each \(n\in\mathbb{N}\) and each $w=w_0\dots w_{n-1} \in \mathbb{F}_m^+$, we assign a metric $d_w$ on $X$ by setting
	\[
	d_w(x_1, x_2) =\max\{d(x_1,x_2), \max_{i\in n^*} d(f_{\overline{w(i)} }x_1, f_{\overline{w(i)} }x_2)\}\text{, } x_1\text{, }x_2\in X.
	\]
	Equivalently, the maximum is taken over the empty suffix \(e\) and all nonempty suffixes of \(\overline{w}\). Clearly, if $\overline{w} \le \overline{w'}$, then $d_w(x_1, x_2) \le d_{w'}(x_1, x_2)$ for all $x_1, x_2 \in X$.
	
	\subsection{Topological entropy of free semigroup actions}
	\label{subsec:cover-entropy}
	In this subsection, we recall the definitions of topological entropy of free semigroup actions; see
	\cite{bufetov1999topological,tang2018properties} for details.
	
	Let \(\varepsilon > 0\). A subset \(E\) of \(X\) is called a \((w, \varepsilon, \mathcal{F})\)-spanning subset if for any \(x \in X\), there exists \(y \in E\) such that \(d_w(x, y) < \varepsilon\). The minimal cardinality of a \((w, \varepsilon, \mathcal{F})\)-spanning subset of \(X\) is denoted by \(B(w, \varepsilon, \mathcal{F})\).
	
	A subset \(F\) of \(X\) is called a \((w, \varepsilon, \mathcal{F})\)-separated subset if for any \(x, y \in F\), \(x \neq y\) implies \(d_w(x, y) \geq \varepsilon\). The maximal cardinality of a \((w, \varepsilon, \mathcal{F})\)-separated subset of \(X\) is denoted by \(N(w, \varepsilon, \mathcal{F})\).
	
	Let
	\begin{equation}
		\begin{aligned}
			B(n, \varepsilon,\mathcal{F}) &= \frac{1}{m^n} \sum_{|w|=n} B(w, \varepsilon,\mathcal{F}), \\
			N(n, \varepsilon,\mathcal{F}) &= \frac{1}{m^n} \sum_{|w|=n} N(w, \varepsilon,\mathcal{F}).
		\end{aligned}
	\end{equation}
	Obviously,
	\[
	B(w, \varepsilon/2,\mathcal{F}) \ge N(w, \varepsilon,\mathcal{F}) \ge B(w, \varepsilon,\mathcal{F}),
	\]
	whence
	\begin{equation}\label{ineq:spn}
		B(n, \varepsilon/2,\mathcal{F}) \ge N(n, \varepsilon,\mathcal{F}) \ge B(n, \varepsilon,\mathcal{F}).
	\end{equation}
	
	\begin{definition}
		\label{def:free-semigroup-entropy}
		The topological entropy of a free semigroup action is defined by
		\[
		h(\mathcal{F}) = \lim_{\varepsilon \to 0} \limsup_{n \to \infty}\frac{1}{n} \log B(n, \varepsilon,\mathcal{F}).
		\]
		It follows from inequality \eqref{ineq:spn} that 
		\[
		h(\mathcal{F}) = \lim_{\varepsilon \to 0} \limsup_{n \to \infty}\frac{1}{n} \log N(n, \varepsilon,\mathcal{F}).
		\]
	\end{definition}
	\begin{remark}
		\label{rem:single-generator-entropy}
		If \( m = 1 \) and $f=f_0$, this definition coincides with Bowen's entropy for the classical dynamical system \( (X, f) \).
	\end{remark}
	
	\begin{lemma}[Fekete's subadditive lemma]
		\label{lem:fekete-subadditive}
		Let $(a_n)_{n\ge1}$ be a sequence of real numbers satisfying
		\[
		a_{k+l}\le a_k+a_l\text{ for all }k,l\ge1.
		\]
		Then the limit
		\[
		\lim_{n\to\infty}\frac{a_n}{n}
		\]
		exists and
		\[
		\lim_{n\to\infty}\frac{a_n}{n}
		=
		\inf_{n\ge1}\frac{a_n}{n}.
		\]
	\end{lemma}
	
	Let $\alpha, \beta$ be two open covers of $X$. We use $\alpha \vee \beta$ to denote the open cover consisting of all sets of the form $A \cap B$ where $A \in \alpha, B \in \beta$. We write $\alpha \preceq \beta$ if $\beta$ is a refinement of $\alpha$, that is, every member of $\beta$ is a subset of a member of $\alpha$. 
	
	Assume \(n\in\mathbb{N}\) and $w = w_0 w_1 \dots w_{n-1} \in \mathbb{F}_m^+$, where $w_i \in \{0, 1, \dots, m-1\}$ for all $i = 0, \dots, n-1$. For any open cover $\mathcal{U}$ of $X$, write $f_{w}^{-1}\mathcal{U} = \{f_{w}^{-1}U : U \in \mathcal{U}\}$ and $\mathcal{U}_{w,n} = \mathcal{U}\vee\bigvee_{i\in n^*} f_{\overline{w(i)} }^{-1}\mathcal{U}$. Denote by $\mathcal{N}(\mathcal{U},\mathcal{F})$ the minimal cardinality of a subcover chosen from $\mathcal{U}$.
	
	Let
	\[
	\mathcal{N}(\mathcal{U}, n, \mathcal{F}) = \frac{1}{m^n} \sum_{|w|=n} \mathcal{N}(\mathcal{U}_{w,n}, \mathcal{F}),
	\]
	and set
	\[
	h_{top}(\mathcal{U}, \mathcal{F}) = \limsup_{n \to \infty} \frac{1}{n} \log \mathcal{N}(\mathcal{U}, n, \mathcal{F}).
	\]
	
	The following theorem shows that the topological entropy of free semigroup actions can also be defined by open covers. This notion was extended to topological pressure by Lin et al. \cite{lin2018measure}.
	
	\begin{theorem}[Theorem 2.4 \cite{tang2018properties}]
		\label{thm:cover-entropy}
		\[
		h(\mathcal{F}) = \sup_{\mathcal{U}} \{ h_{top}(\mathcal{U}, \mathcal{F}) : \mathcal{U} \text{ is an open cover of } X \}.
		\]
	\end{theorem}
	
	\subsection{Nonlinear topological pressure}
	
	We first recall the notion of nonlinear topological pressure introduced by Buzzi, Kloeckner, and Leplaideur in \cite{buzzi2023nonlinear} as a generalization of the classical topological pressure. Let \((X, d)\) be a compact metric space and \( T : X \to X \) a continuous map on \( X \). For each \( n\in\mathbb{N} \) we define the metric
	\[
	d_n(x, y) = \max \{ d(T^k(x), T^k(y)) : k = 0, \dots, n - 1 \}.
	\]
	Take \( n\in\mathbb{N} \) and \( \varepsilon > 0 \). A finite set \( U \subset X \) is called an \((n, \varepsilon)\)-cover of \( X \) if \(\bigcup_{x \in U} B_n(x, \varepsilon) = X\), where
	\[
	B_n(x, \varepsilon) = \{ y \in X : d_n(y, x) < \varepsilon \}.
	\]
	
	Given a continuous function \( F : \mathbb{R} \to \mathbb{R} \), the \textit{nonlinear topological pressure} of a continuous function \( \varphi : X \to \mathbb{R} \) is defined by
	\[
	P_F(\varphi,T) = \lim_{\varepsilon \to 0} \limsup_{n \to \infty} \frac{1}{n} \log \inf_U \sum_{x \in U} \exp \left[ nF\left(\frac{S_n\varphi(x)}{n}\right) \right],
	\]
	where \( S_n\varphi = \sum_{k=0}^{n-1} \varphi \circ T^k \), with the infimum taken over all \((n, \varepsilon)\)-covers \( U \).
	
	Let \(\mathcal{M}(X,T)\) denote the set of all \(T\)-invariant Borel probability measures on \(X\). Following \cite{buzzi2023nonlinear}, we say that the pair \((T,\varphi)\) has an \textit{abundance of ergodic measures} if for every \(\mu\in\mathcal{M}(X,T)\), \(h\in\mathbb{R}\) with \(h<h_\mu(T)\), and \(\varepsilon>0\), there exists an ergodic measure \(\nu\in\mathcal{M}(X,T)\) such that
	\[
	h_\nu(T) > h \quad \text{and} \quad \left| \int_X \varphi \, d\nu - \int_X \varphi \, d\mu \right| < \varepsilon.
	\]
	They proved that the variational principle
	\[
	P_F(\varphi,T)
	=
	\sup_{\mu\in\mathcal{M}(X,T)}
	\left\{
	h_\mu(T)+F\left(\int_X\varphi\,d\mu\right)
	\right\}
	\]
	holds whenever either \((T,\varphi)\) has an abundance of ergodic measures or \(F\) is convex. We say that \( \nu \in \mathcal{M} (X,T)\) is an \textit{equilibrium measure for \((F, \varphi)\)} with respect to \( T \) if
	\[
	P_F(\varphi,T) = h_\nu(T) + F\left( \int_X \varphi \, d\nu \right).
	\]
	
	Now we give the definitions of nonlinear topological pressure by spanning sets and separated sets. A subset \(E\subset X\) is called \((n,\varepsilon)\)-spanning if, for every \(y\in X\), there exists \(x\in E\) such that \(d_n(x,y)<\varepsilon\). A subset \(K\subset X\) is called \((n,\varepsilon)\)-separated if \(d_n(x,y)\ge \varepsilon\) for any distinct \(x,y\in K\).
	
	Let \(F:\mathbb R\to\mathbb R\) be continuous. For \(n\geq 1\) and
	\(\varepsilon>0\), put
	\[
	R_n(F,\varepsilon,\varphi,T)
	=
	\inf\left\{
	\sum_{x\in C}
	\exp\left[
	nF\left(\frac{S_n\varphi(x)}{n}\right)
	\right]:
	C\subset X \text{ is finite and }
	X=\bigcup_{x\in C}B_n(x,\varepsilon)
	\right\}.
	\]
	Put
	\[
	Q_n(F,\varepsilon,\varphi,T)
	=
	\inf\left\{
	\sum_{x\in E}
	\exp\left[
	nF\left(\frac{S_n\varphi(x)}{n}\right)
	\right]:
	E \text{ is an }(n,\varepsilon)\text{-spanning set of }X
	\right\},
	\]
	and
	\[
	P_n(F,\varepsilon,\varphi,T)
	=
	\sup\left\{
	\sum_{x\in E}
	\exp\left[
	nF\left(\frac{S_n\varphi(x)}{n}\right)
	\right]:
	E \text{ is an }(n,\varepsilon)\text{-separated set of }X
	\right\}.
	\]
	Define
	\[
	P_{\mathrm{spn}}(F,\varphi,T)
	=
	\lim_{\varepsilon\to0}
	\limsup_{n\to\infty}
	\frac1n\log Q_n(F,\varepsilon,\varphi,T),
	\]
	and
	\[
	P_{\mathrm{sep}}(F,\varphi,T)
	=
	\lim_{\varepsilon\to0}
	\limsup_{n\to\infty}
	\frac1n\log P_n(F,\varepsilon,\varphi,T).
	\]
	
	\begin{definition}
		\label{def:nonlinear-cover-q-p}
		Let \(\mathcal U\) be a finite open cover of \(X\). For \(n\geq 1\), put
		\(\mathcal U_0^{n-1}
		=
		\bigvee_{k=0}^{n-1}T^{-k}\mathcal U.
		\)
		Define
		\[
		q_n(\mathcal U,F,\varphi,T)
		=
		\inf\left\{
		\sum_{V\in\mathcal V}
		\inf_{x\in V}
		\exp\left[
		nF\left(\frac{S_n\varphi(x)}{n}\right)
		\right]:
		\mathcal V \text{ is a finite subcover of }\mathcal U_0^{n-1}
		\right\},
		\]
		and
		\[
		p_n(\mathcal U,F,\varphi,T)
		=
		\inf\left\{
		\sum_{V\in\mathcal V}
		\sup_{x\in V}
		\exp\left[
		nF\left(\frac{S_n\varphi(x)}{n}\right)
		\right]:
		\mathcal V \text{ is a finite subcover of }\mathcal U_0^{n-1}
		\right\}.
		\]\end{definition}
	
	Clearly,
	\[
	q_n(\mathcal U,F,\varphi,T)
	\leq
	p_n(\mathcal U,F,\varphi,T).
	\]
	Define
	\[
	P_{q}(F,\varphi,T)
	=
	\sup_{\mathcal U}
	\limsup_{n\to\infty}
	\frac1n\log q_n(\mathcal U,F,\varphi,T),
	\]
	where the supremum is taken over all finite open covers of \(X\). Here \(\mathrm{diam}(\mathcal{U})=\max_{U\in\mathcal{U}}\mathrm{diam}(U)\). Moreover,
	define
	\[
	P_{p}(F,\varphi,T)
	=
	\lim_{\delta\to0}
	\sup_{\operatorname{diam}(\mathcal U)<\delta}
	\limsup_{n\to\infty}
	\frac1n\log p_n(\mathcal U,F,\varphi,T),
	\]where the supremum is taken over finite open covers of \(X\).
	
	The following theorem shows that the open-cover definition is equivalent to
	the Bowen-ball formulation of nonlinear topological pressure.
	
	\begin{theorem}
		\label{thm:nonlinear-pressure-equivalence}
		Let \(T:X\to X\) be a continuous map on a compact metric space \((X,d)\),
		\(\varphi\in C(X,\mathbb R)\) and \(F:\mathbb R\to\mathbb R\) be
		continuous. Then
		\[
		P_F(\varphi,T)
		=
		P_{\mathrm{spn}}(F,\varphi,T)
		=
		P_{\mathrm{sep}}(F,\varphi,T)
		=
		P_{q}(F,\varphi,T)
		=
		P_{p}(F,\varphi,T).
		\]
	\end{theorem}
	
	\begin{proof}
		By definition, a finite set \(C\subset X\) satisfies
		\(
		X=\bigcup_{x\in C}B_n(x,\varepsilon)
		\)
		if and only if \(C\) is an \((n,\varepsilon)\)-spanning set. Therefore,
		\[
		R_n(F,\varepsilon,\varphi,T)
		=
		Q_n(F,\varepsilon,\varphi,T).
		\]
		It follows that
		\[
		P_F(\varphi,T)=P_{\mathrm{spn}}(F,\varphi,T).
		\]
		
		We next prove that
		\[
		P_{\mathrm{spn}}(F,\varphi,T)
		=
		P_{\mathrm{sep}}(F,\varphi,T).
		\]
		It is easy to show that 
		\(
		\frac{S_n\varphi(x)}{n}\in I_\varphi
		:=
		[\min_X\varphi,\max_X\varphi]
		\)
		for every \(x\in X\) and every \(n\in\mathbb{N}\). Since \(\varphi\) is uniformly continuous on \(X\) and \(F\) is uniformly continuous
		on \(I_\varphi\), there exists a nonnegative function
		\(\eta(t)\to0\) as \(t\to0\) such that
		\[
		d_n(x,y)<t
		\Longrightarrow
		\left|
		F\left(\frac{S_n\varphi(x)}{n}\right)
		-
		F\left(\frac{S_n\varphi(y)}{n}\right)
		\right|
		\leq \eta(t).
		\]
		Hence
		\[
		d_n(x,y)<t
		\Longrightarrow
		\exp\left[
		nF\left(\frac{S_n\varphi(x)}{n}\right)
		\right]
		\leq
		e^{n\eta(t)}
		\exp\left[
		nF\left(\frac{S_n\varphi(y)}{n}\right)
		\right].
		\]
		
		Let \(E_1\) be a maximal \((n,\varepsilon)\)-separated set. Then \(E_1\) is
		\((n,\varepsilon)\)-spanning. Therefore,
		\[
		Q_n(F,\varepsilon,\varphi,T)
		\leq
		\sum_{x\in E_1}
		\exp\left[
		nF\left(\frac{S_n\varphi(x)}{n}\right)
		\right]
		\leq
		P_n(F,\varepsilon,\varphi,T).
		\]
		Consequently,
		\[
		P_{\mathrm{spn}}(F,\varphi,T)
		\leq
		P_{\mathrm{sep}}(F,\varphi,T).
		\]
		
		Conversely, let \(E_2\) be an \((n,\varepsilon/2)\)-spanning set and let
		\(E_1\) be an \((n,\varepsilon)\)-separated set. For each \(x\in E_1\), choose
		\(\pi(x)\in E_2\) such that
		\[
		d_n(x,\pi(x))<\varepsilon/2.
		\]
		The map \(\pi:E_1\to E_2\) is injective. Thus
		\[
		\sum_{x\in E_1}
		\exp\left[
		nF\left(\frac{S_n\varphi(x)}{n}\right)
		\right]
		\leq
		e^{n\eta(\varepsilon/2)}
		\sum_{x\in E_1}
		\exp\left[
		nF\left(\frac{S_n\varphi(\pi(x))}{n}\right)
		\right].
		\]
		Therefore,
		\[
		\sum_{x\in E_1}
		\exp\left[
		nF\left(\frac{S_n\varphi(x)}{n}\right)
		\right]
		\leq
		e^{n\eta(\varepsilon/2)}
		\sum_{y\in E_2}
		\exp\left[
		nF\left(\frac{S_n\varphi(y)}{n}\right)
		\right].
		\]
		Taking the supremum over all \((n,\varepsilon)\)-separated sets \(E_1\) and
		then the infimum over all \((n,\varepsilon/2)\)-spanning sets \(E_2\), we get
		\[
		P_n(F,\varepsilon,\varphi,T)
		\leq
		e^{n\eta(\varepsilon/2)}
		Q_n(F,\varepsilon/2,\varphi,T).
		\]
		Applying $(1/n)\log$ to both sides, taking $\limsup_{n\to\infty}$, and then letting $\varepsilon\downarrow0$, we obtain
		\[
		P_{\mathrm{sep}}(F,\varphi,T)
		\leq
		P_{\mathrm{spn}}(F,\varphi,T).
		\]
		Hence
		\[
		P_{\mathrm{spn}}(F,\varphi,T)
		=
		P_{\mathrm{sep}}(F,\varphi,T).
		\]
		
		We now compare the spanning definition with the open-cover definition.
		Let \(\mathcal U\) be a finite open cover of \(X\) and \(\lambda>0\)
		a Lebesgue number of \(\mathcal U\). If \(E\) is an
		\((n,\lambda/2)\)-spanning set, then for each \(x\in E\), the Bowen ball
		\(B_n(x,\lambda/2)\) is contained in some element of
		\(\mathcal U_0^{n-1}\). Hence one can choose a finite subcover
		\(\mathcal V\) of \(\mathcal U_0^{n-1}\) such that
		\[
		q_n(\mathcal U,F,\varphi,T)
		\leq
		\sum_{V\in\mathcal V}
		\inf_{y\in V}
		\exp\left[
		nF\left(\frac{S_n\varphi(y)}{n}\right)
		\right]
		\leq
		\sum_{x\in E}
		\exp\left[
		nF\left(\frac{S_n\varphi(x)}{n}\right)
		\right].
		\]
		Taking the infimum over all \((n,\lambda/2)\)-spanning sets \(E\), we obtain
		\[
		q_n(\mathcal U,F,\varphi,T)
		\leq
		Q_n(F,\lambda/2,\varphi,T).
		\]
		Therefore,
		\[
		P_{q}(F,\varphi,T)
		\leq
		P_{\mathrm{spn}}(F,\varphi,T).
		\]
		
		Conversely, let \(\varepsilon>0\). Choose a finite open cover \(\mathcal U\)
		with
		\(
		\operatorname{diam}(\mathcal U)<\varepsilon.
		\)
		Let \(\mathcal V\) be a finite subcover of
		\(\mathcal U_0^{n-1}\). For each \(V\in\mathcal V\), choose \(x_V\in V\) such
		that
		\[
		\exp\left[
		nF\left(\frac{S_n\varphi(x_V)}{n}\right)
		\right]
		\leq
		\inf_{x\in V}
		\exp\left[
		nF\left(\frac{S_n\varphi(x)}{n}\right)
		\right]
		+\rho,
		\]
		where \(\rho>0\) is arbitrary. Since \(\mathcal V\) covers \(X\) and each
		\(V\in\mathcal V\) has \(d_n\)-diameter less than \(\varepsilon\), the set
		\[
		E=\{x_V:V\in\mathcal V\}
		\]
		is an \((n,\varepsilon)\)-spanning set. Hence
		\[
		Q_n(F,\varepsilon,\varphi,T)
		\leq
		\sum_{V\in\mathcal V}
		\exp\left[
		nF\left(\frac{S_n\varphi(x_V)}{n}\right)
		\right].
		\]
		Letting \(\rho\to0\), we obtain
		\[
		Q_n(F,\varepsilon,\varphi,T)
		\leq
		\sum_{V\in\mathcal V}
		\inf_{x\in V}
		\exp\left[
		nF\left(\frac{S_n\varphi(x)}{n}\right)
		\right].
		\]
		Taking the infimum over all finite subcovers \(\mathcal V\) of
		\(\mathcal U_0^{n-1}\), we get
		\[
		Q_n(F,\varepsilon,\varphi,T)
		\leq
		q_n(\mathcal U,F,\varphi,T).
		\]
		It follows that
		\[
		P_{\mathrm{spn}}(F,\varphi,T)
		\leq
		P_{q}(F,\varphi,T).
		\]
		Therefore,
		\[
		P_F(\varphi,T)
		=
		P_{q}(F,\varphi,T).
		\]
		
		Finally, we compare \(q_n\) and \(p_n\). If
		\(\operatorname{diam}(\mathcal U)<\delta\), then every element
		\(V\in\mathcal U_0^{n-1}\) has \(d_n\)-diameter less than \(\delta\). Hence,
		for every \(V\in\mathcal U_0^{n-1}\),
		\[
		\sup_{x\in V}
		\exp\left[
		nF\left(\frac{S_n\varphi(x)}{n}\right)
		\right]
		\leq
		e^{n\eta(\delta)}
		\inf_{x\in V}
		\exp\left[
		nF\left(\frac{S_n\varphi(x)}{n}\right)
		\right].
		\]
		Therefore,
		\[
		q_n(\mathcal U,F,\varphi,T)
		\leq
		p_n(\mathcal U,F,\varphi,T)
		\leq
		e^{n\eta(\delta)}
		q_n(\mathcal U,F,\varphi,T).
		\]
		Applying $(1/n)\log$, taking $\limsup_{n\to\infty}$ and the supremum over all finite open covers with $\operatorname{diam}(\mathcal U)<\delta$, and then letting $\delta\downarrow0$, we obtain
		\[
		P_{p}(F,\varphi,T)
		=
		P_{q}(F,\varphi,T).
		\]
		Combining the above equalities gives
		\[
		P_F(\varphi,T)
		=
		P_{\mathrm{spn}}(F,\varphi,T)
		=
		P_{\mathrm{sep}}(F,\varphi,T)
		=
		P_{q}(F,\varphi,T)
		=
		P_{p}(F,\varphi,T).
		\]
		The proof is complete.
	\end{proof}

	\section{The intricacy and average sample complexity of free semigroup actions}\label{sec3}
	\subsection{Definitions of the topological intricacy and average sample complexity }
	Throughout this section, $X$ is a compact metric space, the generators are continuous and surjective, and $h_{\mathrm{top}}(\mathcal F):=h(\mathcal F)<\infty$. Let $\mathcal C_X^o$ denote the family of finite open covers of $X$. We use the coefficient systems specified earlier:
	\[
	c_S^n=\int_{[0,1]}x^{|S|}(1-x)^{n-|S|}\,\lambda_c(dx),
	\]
	where $\lambda_c$ is a symmetric probability measure on \([0,1]\) and satisfies $\lambda_c(\{0,1\})=0$.
	Let $n\in\mathbb{N}$. Assume $w = w_0 w_1 \dots w_{n-1} \in \mathbb{F}_m^+$, where $w_i \in \{0, 1, \dots, m-1\}$ for $i = 0, \dots, n-1$. Given $S\subset n^*$ and $\mathcal{U}\in\mathcal{C}_X^o$, set $\mathcal{U}_{w,S}:=\bigvee_{i\in S}f_{\overline{w(i)}}^{-1}\mathcal{U}$, with $\mathcal U_{w,\emptyset}=\{X\}$. Define
	\label{subsec:intricacy-asc-definitions}\[
	\mathcal{N}(\mathcal{U}_{S}, n, \mathcal{F}) = \frac{1}{m^n} \sum_{|w|=n} \mathcal{N}(\mathcal{U}_{w,S},\mathcal{F}).
	\]
	\begin{proposition}
		\label{prop:cover-shift-submultiplicative}
		Let \( \mathcal{U}\in\mathcal{C}^o_X \). For $k,l\in\mathbb N$, the following properties hold:
		\begin{itemize}
			\item[\textup{(1)}] Let $w=w_kw_l\in \mathbb{F}^+_m$ with $|w_k|=k$ and $|w_l|=l$. If $V\subset (k+l)^*\setminus k^*$, we have
			\[\mathcal{N}(\mathcal{U}_{w_l,{V-k}},\mathcal{F})=\mathcal{N}(\mathcal{U}_{w,V},\mathcal{F}),\] where $V-k=\{v-k:v\in V\}\subset l^*$.
			\item [\textup{(2)}]If $S=S_1\sqcup S_2\subset (k+l)^*$,$S_1\subset k^*$, $S_2\subset (k+l)^*\setminus k^*$, then\[\mathcal{N}(\mathcal{U}_{S},k+l,\mathcal{F})\le \mathcal{N}(\mathcal{U}_{S_1},k,\mathcal{F})\cdot\mathcal{N}(\mathcal{U}_{S_2-k},l,\mathcal{F}).\]
		\end{itemize}
		\begin{proof}
			(1) Let $w=w_kw_l\in \mathbb{F}^+_m$ with $|w_k|=k$ and $|w_l|=l$. Since $\bigvee_{j\in V}f_{\overline{w(j)} }^{-1}\mathcal{U}=f_{\overline{w_k} }^{-1}\bigvee_{i\in V-k}f_{\overline{w_l(i)}}^{-1}\mathcal{U}$ and \(f_{\overline{w_k}}\) is surjective, we have 
			\[
			\mathcal{N}(\mathcal{U}_{w_l,V-k},\mathcal{F})=\mathcal{N}(\mathcal{U}_{w,V},\mathcal{F}).
			\]
			
			(2) Let $w=w_kw_l\in \mathbb{F}^+_m$ with $|w_k|=k$ and $|w_l|=l$. Since
			\(\mathcal{U}_{w,S}= \mathcal{U}_{w_k,S_1}\vee f_{\overline{w_k} }^{-1}\mathcal{U}_{w_l,S_2-k},\)
			we have \[
			\mathcal{N}(\mathcal{U}_{w,S},\mathcal{F})\le \mathcal{N}(\mathcal{U}_{w_k,S_1},\mathcal{F})\cdot\mathcal{N}(\mathcal{U}_{w_l,S_2-k},\mathcal{F}).
			\]    
			So we have
			$$
			\begin{aligned}
				\mathcal{N}(\mathcal{U}_{S},k+l,\mathcal{F})&=\frac{1}{m^k}\frac{1}{m^l}\sum_{|w_k|=k}\sum_{|w_l|=l}\mathcal{N}(\mathcal{U}_{w,S},\mathcal{F})\\
				&\le\left(\frac{1}{m^k}\sum_{|w_k|=k}\mathcal{N}(\mathcal{U}_{w_k,S_1},\mathcal{F})\right)\cdot\left(\frac{1}{m^l}\sum_{|w_l|=l}\mathcal{N}(\mathcal{U}_{w_l,S_2-k},\mathcal{F})\right)\\
				&=\mathcal{N}(\mathcal{U}_{S_1},k,\mathcal{F})\cdot\mathcal{N}(\mathcal{U}_{S_2-k},l,\mathcal{F}).
			\end{aligned}
			$$
		\end{proof}
	\end{proposition}
	\begin{definition}
		\label{def:finite-intricacy-asc}
		Let $\mathcal U\in\mathcal C_X^o$, and let $(c_S^n)$ be a system of coefficients. The \textit{topological average sample complexity function} of \(\mathcal{F}\) with respect to \(\mathcal{U}\) is defined by
		\begin{equation}\label{1}
			\operatorname{Asc}(\mathcal{U},  n, \mathcal{F}) = \frac{1}{n} \sum_{S \subset n^*} c^n_S \log \mathcal{N}(\mathcal{U}_{S}, n, \mathcal{F}).
		\end{equation}
		The \textit{topological intricacy function} of \(\mathcal{F}\) with respect to \(\mathcal{U}\) is defined by
		\begin{equation}\label{2}
			\operatorname{Int}(\mathcal{U}, n,\mathcal{F}) = \frac{1}{n} \sum_{S \subset n^*} c^n_S \log \left( \frac{\mathcal{N}(\mathcal{U}_{S}, n, \mathcal{F}) \mathcal{N}(\mathcal{U}_{n^*\setminus S}, n, \mathcal{F})}{\mathcal{N}(\mathcal{U}_{n^*},n,\mathcal{F})} \right).
		\end{equation}
	\end{definition}
	Note that
	\[
	\begin{aligned}
		&\frac{1}{n} \sum_{S \subset n^*} c^n_S \log \left( \frac{\mathcal{N}(\mathcal{U}_{S}, n, \mathcal{F}) \mathcal{N}(\mathcal{U}_{n^*\setminus S}, n, \mathcal{F})}{\mathcal{N}(\mathcal{U}_{n^*},n,\mathcal{F})} \right)\\
		&= \frac{1}{n} \sum_{S \subset n^*} \left( c_S^n \log \mathcal{N}(\mathcal{U}_{S}, n, \mathcal{F}) + c_S^n \log\mathcal{N}(\mathcal{U}_{n^*\setminus S}, n, \mathcal{F}) - c_S^n \log \mathcal{N}(\mathcal{U}_{n^*},n,\mathcal{F})\right) \\
		&= 2 \left( \frac{1}{n} \sum_{S \subset n^*} c_S^n \log \mathcal{N}(\mathcal{U}_{S}, n, \mathcal{F})\right) - \frac{1}{n} \log\mathcal{N}(\mathcal{U}_{n^*},n,\mathcal{F})
	\end{aligned}
	\]
	and by Proposition \ref{prop:cover-shift-submultiplicative} and Fekete's lemma,
	\[
	\lim_{n \to \infty} \frac{1}{n}\log \mathcal{N}(\mathcal{U}_{n^*},n,\mathcal{F}) = \inf_{n\ge1} \frac{1}{n} \log \mathcal{N}(\mathcal{U}_{n^*},n,\mathcal{F})= h_{\text{top}}( \mathcal{U}, \mathcal{F}),
	\]
	the classical topological entropy of $\mathcal{F}$ with respect to \( \mathcal{U} \). Thus, to calculate intricacy, it remains to study
	\[
	\lim_{n \to \infty} \frac{1}{n} \sum_{S \subset n^*} c_S^n \log \mathcal{N}(\mathcal{U}_{S}, n, \mathcal{F}).
	\]
	\begin{theorem}
		\label{thm:bn-subadditive}
		Let \(\mathcal{U}\in\mathcal{C}^o_X\) and \(c^n_S\) a system of coefficients. Define
		\[
		b_n := \sum_{S \subset n^*} c^n_S \log \mathcal{N}(\mathcal{U}_{S}, n, \mathcal{F}).
		\]
		Then \(b_{k+l} \leq b_k + b_l\) for all \(k, l \in \mathbb{N}\).
	\end{theorem}
	\begin{proof}
		Let \(S \subset (k+l)^*\) and define $U(S) = S \cap k^*, V(S) = S \cap [(k+l)^* \setminus k^*]$, \(W(S)=V(S)-k\).
		By Proposition \ref{prop:cover-shift-submultiplicative} (2),
		\(
		\mathcal{N}(\mathcal{U}_{S},k+l,\mathcal{F}) \leq \mathcal{N}(\mathcal{U}_{U(S)},k, \mathcal{F})\cdot\mathcal{N}(\mathcal{U}_{W(S)},l,\mathcal{F}).
		\)
		Write \(U(S) = U\), \(V(S) = V\) and \(W(S) = W\) .
		Then for all $ k, l\ge1$, we obtain
		\[
		\begin{aligned}
			b_{k+l} &= \sum_{S \subset (k+l)^*} \int_{[0,1]} x^{|S|}(1-x)^{k+l-|S|} \lambda_c(dx) \log \mathcal{N}(\mathcal{U}_{S}, k+l, \mathcal{F})\\
			&= \int_{[0,1]} \sum_{S \subset (k+l)^*} x^{|S|}(1-x)^{k+l-|S|} \log \mathcal{N}(\mathcal{U}_{S}, k+l, \mathcal{F}) \lambda_c(dx) \\
			&\le \sum_{U \subset k^*} \int_{[0,1]} x^{|U|}(1-x)^{k-|U|} \lambda_c(dx) \log \mathcal{N}(\mathcal{U}_{U}, k, \mathcal{F})\\& + \sum_{W \subset l^*} \int_{[0,1]} x^{|W|}(1-x)^{l-|W|} \lambda_c(dx) \log \mathcal{N}(\mathcal{U}_{W}, l, \mathcal{F})= b_k + b_l.
		\end{aligned}
		\]
	\end{proof}
	
	By Lemma 2.1, the limits in the following definitions exist.
	
	\begin{definition}
		\label{def:intricacy-asc-limits}
		Let $\mathcal U\in\mathcal C_X^o$, and let $(c_S^n)$ be a system of coefficients. Define the \textit{topological intricacy} of \( \mathcal{F} \) with respect to \( \mathcal{U} \) by
		\[
		\operatorname{Int}(\mathcal{U}, \mathcal{F}) := \lim_{n \to \infty}\frac{1}{n} \sum_{S \subset n^*} c^n_S \log \left( \frac{\mathcal{N}(\mathcal{U}_{S}, n, \mathcal{F}) \mathcal{N}(\mathcal{U}_{n^*\setminus S}, n, \mathcal{F})}{\mathcal{N}(\mathcal{U}_{n^*},n,\mathcal{F})} \right).
		\]
		The \textit{topological average sample complexity} of \( \mathcal{F}\) with respect to \( \mathcal{U} \) is defined by  
		\[
		\operatorname{Asc}(\mathcal{U}, \mathcal{F}) := \lim_{n \to \infty} \frac{1}{n} \sum_{S \subset n^*}  c_S^n \log \mathcal{N}(\mathcal{U}_{S}, n, \mathcal{F}).
		\]
		Consequently,
		\begin{equation}\label{eq:int-2asc-h}
			\operatorname{Int}(\mathcal{U}, \mathcal{F}) = 2 \operatorname{Asc}(\mathcal{U}, \mathcal{F}) - h_{\text{top}}(\mathcal{U}, \mathcal{F}).
		\end{equation}
		
	\end{definition}
	
	\begin{remark}
		\label{rem:asc-infimum}
		For each finite open cover \(\mathcal{U}\),
		\[
		\operatorname{Asc}(\mathcal{U}, \mathcal{F}) = \inf_{n\ge1} \frac{1}{n} \sum_{S \subset n^*} c_S^n \log \mathcal{N}(\mathcal{U}_S,n,\mathcal{F}).
		\]This follows from Lemma \ref{lem:fekete-subadditive}.
		
	\end{remark}
	
	\begin{proposition}
		\label{prop:asc-int-entropy-bound}
		For each finite open cover \( \mathcal{U} \), \( \operatorname{Asc}(\mathcal{U}, \mathcal{F}) \leq h_{\text{top}}(\mathcal{U}, \mathcal{F}) \), and hence
		\[
		\operatorname{Int}(\mathcal{U}, \mathcal{F})  \leq h_{\text{top}}(\mathcal{U}, \mathcal{F})\le h_{\text{top}}(\mathcal{F}).
		\]
	\end{proposition}
	
	\begin{proof}
		For every finite open cover \( \mathcal{U} \), $n\in\mathbb{N}$ and every subset \( S \subset n^* \), \( \mathcal{N}(\mathcal{U}_S,n,\mathcal{F}) \leq \mathcal{N}(\mathcal{U}_{n^*},n,\mathcal{F}) \).
	\end{proof}
	
	We can now define naturally the topological intricacy and average sample complexity, respectively, by
	$$\mathrm{Int}( \mathcal{F}):=\sup_{\mathcal{U}\in\mathcal{C}^o_X}\mathrm{Int}(\mathcal{U}, \mathcal{F})\text{ , }\mathrm{Asc}(\mathcal{F}):=\sup_{\mathcal{U}\in\mathcal{C}^o_X}\mathrm{Asc}(\mathcal{U}, \mathcal{F}).$$
	
	\subsection{The relationship of intricacy and average sample complexity to topological entropy}
	\label{subsec:intricacy-asc-entropy}
	The following theorem shows that, when $c_S^n=2^{-n}$ for all $S$, the supremum over all open covers of the corresponding topological average sample complexity equals the classical topological entropy of free semigroup actions. 
	
	\begin{theorem}
		\label{thm:binary-asc-int-entropy}
		Let \((X, d)\) be a compact metric space and \(\mathcal{F} = \{f_0, f_1, \dots, f_{m-1}\}\), where \(f_0, f_1, \dots, f_{m-1}\) are continuous surjective maps from \(X\) to \(X\). Fix the system of coefficients \(c_S^n = 2^{-n}\). Then
		\begin{equation}\label{eq: h-eq-asc}
			\mathrm{Asc}(\mathcal{F}) = h_{\text{top}}(\mathcal{F}) \text{ , } \mathrm{Int}( \mathcal{F}) = h_{\text{top}}(\mathcal{F}).
		\end{equation}
	\end{theorem}
	The proof is based on the following idea. For
	\(S=\{s_0,\dots,s_{|S|-1}\}\subset n^*\), write
	\(S+k^*:=\bigcup_{s\in S}(s+k^*)\) and
	\(S^{[k]}:=(S+k^*)\cap n^*\).
	For large \(k\) and sufficiently large \(n\), most subsets
	\(S\subset n^*\) have \(S^{[k]}\) occupying almost all of \(n^*\).
	Thus, for a finite open cover \(\mathcal U\), the quantity
	\(\log\mathcal N(\mathcal U_{S^{[k]}},n,\mathcal F)/n\)
	is close to \(h_{\mathrm{top}}(\mathcal U,\mathcal F)\)
	for these subsets. The cover \(\mathcal U^{(k^*)}\) defined
	below satisfies
	\[
	\mathcal N(\mathcal U_{S^{[k]}},n,\mathcal F)
	\le
	\mathcal N((\mathcal U^{(k^*)})_S,n,\mathcal F).
	\]
	Then, by averaging over \(S\), passing to the limit as
	\(n\to\infty\), and letting \(k\to\infty\), we can show that
	\[
	h_{\mathrm{top}}(\mathcal U,\mathcal F)
	\le
	\lim_{k\to\infty}
	\mathrm{Asc}(\mathcal U^{(k^*)},\mathcal F)
	\le
	\mathrm{Asc}(\mathcal F).
	\]
	Taking the supremum over \(\mathcal U\), we prove
	\(\mathrm{Asc}(\mathcal F)=h_{\mathrm{top}}(\mathcal F)\).
	
	In the following lemma, for given \(n,k\in\mathbb N\)
	with \(k<n\) and \(k\) even, we partition \(n^*\) into
	intervals \(K_i\) of length \(k/2\), except possibly the
	last interval. If \(s\in S\cap K_i\), then
	\(s+k^*=\{s,s+1,\ldots,s+k-1\}\) contains \(K_{i+1}\)
	whenever that interval exists. Consequently,
	\(K_{i+1}\subset S^{[k]}\).
	This observation is used in the proof of
	Theorem~\ref{thm:binary-asc-int-entropy} to estimate the
	proportion of subsets \(S\) for which \(S^{[k]}\)
	occupies almost all of \(n^*\). For these subsets,
	\(\log\mathcal N(\mathcal U_{S^{[k]}},n,\mathcal F)/n\)
	approximates the topological entropy of \(\mathcal F\)
	with respect to \(\mathcal U\).
	
	\begin{lemma}\label{lem:b-0}
		\label{lem:bad-subsets}
		Given \(n, k \in \mathbb{N}\) such that \(k\) is even and less than \(n\), break \(n^*\) into \(\lceil 2n/k \rceil - 1\) sets of \(k/2\) consecutive integers and one set of at most \(k/2\) consecutive integers by setting
		\[
		K_i = \left\{ \frac{i-1}{2}k, \ldots, \frac{i}{2}k - 1 \right\} \quad \text{for } i = 1, 2, \ldots, \lceil 2n/k \rceil - 1, \]
		\begin{equation}\label{eq:Ki}
			K_{\lceil 2n/k \rceil} = \left\{ \frac{\lceil 2n/k \rceil - 1}{2}k, \ldots, n - 1 \right\}.
		\end{equation}
		For each subset \(S \subset n^*\), let
		\begin{equation}\label{eq:badset}
			B(S) = \operatorname{card}\{i : S \cap K_i \neq \emptyset\}
		\end{equation}
		denote the number of intervals \( K_i, i = 1, \ldots, \lceil 2n/k \rceil \), that contain at least one element of \( S \). Given  
		\( 0 < \varepsilon < 1 \), define \( \mathcal{B} \), the set of ``bad'' subsets \( S \subset n^* \), by  
		\begin{equation}\label{eq:bad-set}
			\mathcal{B} = \mathcal{B}(n, k, \varepsilon) = \{ S \subset n^* : B(S) \leq (2n/k)(1 - \varepsilon) \}.
		\end{equation}
		
		Then there exists an even \( k \in \mathbb{N} \) such that  
		\[
		\lim_{n \to \infty} \frac{\operatorname{card}(\mathcal{B}(n, k, \varepsilon))}{2^n} = 0.
		\]
	\end{lemma}
	\begin{proof}
		One can refer to \cite{petersen2018dynamical} for a detailed proof.
	\end{proof}
	
	Recall from Proposition \ref{prop:asc-int-entropy-bound} that \(\mathrm{Asc}(\mathcal{U}, \mathcal{F}) \leq h_{\text{top}}(\mathcal{U}, \mathcal{F})\). It suffices  to show that
	\[
	\lim_{k \to \infty} \lim_{n \to \infty} \frac{1}{n} \sum_{S \subset n^*} \frac{1}{2^n}\log \mathcal{N}(\mathcal{U}_{S^{[k]}},n,\mathcal{F}) \ge  \lim_{n \to \infty} \frac{1}{n} \log \mathcal{N}(\mathcal{U}_{n^*},n,\mathcal{F}).
	\]
	By Lemma \ref{lem:fekete-subadditive}, for every $\varepsilon>0$, there is a $k_0$ such that for every $k>k_0$,
	\[
	0 \leq \frac{\log \mathcal{N}(\mathcal{U}_{k^*},k,\mathcal{F})}{k} - h_{\text{top}}(\mathcal{U}, \mathcal{F}) < \varepsilon.
	\]
	Fix \(0<\varepsilon<1\) and an even \(k > \max\{2k_0, 2/\varepsilon\}\). Let \(n > k\). Form the family of bad sets \(\mathcal{B}(n, k, \varepsilon)\) as in the statement of Lemma \ref{lem:b-0} and let the sets \(K_i\) be as in Equation \eqref{eq:Ki}. Suppose \(S \notin \mathcal{B}\). Then \(S\) intersects at least \((2n/k)(1 - \varepsilon)\) of the sets \(K_i\) so we have \(\mathrm{card}(S^{[k]})\geq n(1 - \varepsilon)-k\).
	
	Let \(E = n^* \setminus (S^{[k]})\), and notice that for each path $w\in \mathbb{F}_m^+$ with $|w|=n$,
	\(
	\mathcal{N}(\mathcal{U}_{w,E},\mathcal{F}) \leq |\mathcal{U}|^{|E|} \leq |\mathcal{U}|^{n\varepsilon+k}.
	\)
	So 
	\[
	\frac{1}{m^n}\sum_{|w|=n}\mathcal{N}(\mathcal{U}_{w,S^{[k]}},\mathcal{F})\ge\frac{1}{m^n}\sum_{|w|=n} \mathcal{N}(\mathcal{U}_{w,n^*},\mathcal{F})\cdot|\mathcal{U}|^{-(n\varepsilon+k)}.
	\]
	Therefore, for \(S \notin \mathcal{B}(n,k,\varepsilon)\),
	\[
	\frac{1}{n}\log \mathcal{N}(\mathcal{U}_{S^{[k]}},n,\mathcal{F}) \geq \frac{1}{n}\log \mathcal{N}(\mathcal{U}_{n^*},n,\mathcal{F}) - (\varepsilon+k/n) \log |\mathcal{U}|.
	\]
	So we have
	\[
	\frac{1}{n}\log \mathcal{N}(\mathcal{U}_{S^{[k]}},n,\mathcal{F}) \geq h_{\text{top}}(\mathcal{U}, \mathcal{F}) - (\varepsilon+k/n) \log |\mathcal{U}|.
	\]
	\subsubsection{The case where $c^n_S=2^{-n}$}
	\label{subsubsec:binary-coefficients}
	Proof of Theorem \ref{thm:binary-asc-int-entropy}. For any $0<\varepsilon<1$, we can find $k$ such that $|\mathcal B^c|/2^n\ge1-\varepsilon$ for all sufficiently large $n$. For such $n$,
	\begin{equation}\label{ineq:Estimate}
		\begin{aligned}
			\frac{1}{n}  \sum_{S \subset n^*} \frac{1}{2^n}\log \mathcal{N}(\mathcal{U}_{S^{[k]}},n,\mathcal{F})
			&\geq \frac{|\mathcal{B}^c|}{2^n} \frac{1}{|\mathcal{B}^c|} \sum_{S \in \mathcal{B}^c} \frac{\log \mathcal{N}(\mathcal{U}_{S^{[k]}},n,\mathcal{F})}{n} \\
			&\geq (1 - \varepsilon) \frac{1}{|\mathcal{B}^c|} \sum_{S \in \mathcal{B}^c} \bigl(h_{\text{top}}(\mathcal{U},\mathcal{F}) - (\varepsilon+k/n)  \log |\mathcal{U}|\bigr) \\
			&= (1 - \varepsilon) \frac{1}{|\mathcal{B}^c|} |\mathcal{B}^c| \bigl(h_{\text{top}}( \mathcal{U}, \mathcal{F}) - (\varepsilon+k/n)  \log |\mathcal{U}|\bigr) \\
			&= h_{\text{top}}(\mathcal{U},\mathcal{F}) - \varepsilon h_{\text{top}}(\mathcal{U},\mathcal{F}) - (1 - \varepsilon)( \varepsilon+k/n) \log |\mathcal{U}|.
		\end{aligned}
	\end{equation}
	Letting \( n \to \infty \) and then \( k \to \infty \) in Equation \eqref{ineq:Estimate} gives
	\[
	\begin{aligned}
		\lim_{k \to \infty} \lim_{n \to \infty} \frac{1}{n} \frac{1}{2^n} \sum_{S \subset n^*} \log \mathcal{N}(\mathcal{U}_{S^{[k]}},n,\mathcal{F}) \geq h_{\text{top}}(\mathcal{U},\mathcal{F}) - \varepsilon h_{\text{top}}(\mathcal{U},\mathcal{F}) - (1 - \varepsilon) \varepsilon \log |\mathcal{U}|.
	\end{aligned}
	\]
	
	For every system of coefficients specified above, we now prove that
	\begin{equation}
		\begin{aligned}
			\label{ineq:asc-asc}
			\lim_{n \to \infty} \frac{1}{n} \sum_{S \subset n^*} c^n_S\log \mathcal{N}(\mathcal{U}_{S^{[k]}},n,\mathcal{F})&\le  \lim_{n \to \infty} \frac{1}{n} \sum_{S \subset n^*} c^n_S\log \mathcal{N}((\mathcal{U}^{(k^*)})_S,n,\mathcal{F})\\&=\mathrm{Asc}(\mathcal{U}^{(k^*)},\mathcal{F}),
	\end{aligned}\end{equation}
	where 
	$\mathcal{U}^{(k^*)} := \bigvee_{j=0}^{k-1}\bigvee_{|w|=j} f_{\overline{w} }^{-1} \mathcal{U}
	$.
	
	By the definition of average sample complexity, we have
	\[
	\mathrm{Asc}(\mathcal{U}^{(k^*)},n,\mathcal{F}) = \frac{1}{n}\sum_{S \subset n^*} c^n_S \log \left( \frac{1}{m^n} \sum_{|w|=n} \mathcal{N}\left( {\left(\mathcal{U}^{(k^*)}\right)}_{w,S},\mathcal{F} \right) \right).
	\]
	Fix a word $w$ with $|w|=n$ and $s \in S$. By definition, we have 
	\[
	f_{\overline{w(s)}}^{-1} \mathcal{U}^{(k^*)} = f_{\overline{w(s)}}^{-1} \left( \bigvee_{j=0}^{k-1}\bigvee_{|w'|=j} f_{\overline{w'}}^{-1} \mathcal{U} \right) = \bigvee_{j=0}^{k-1}\bigvee_{|w'|=j} f_{\overline{w(s)w'}}^{-1} \mathcal{U}.
	\]
	
	For each $l \in (s + k^*)\cap n^*$ with \(l\neq s\), there exist $j=l-s\in k^*$ and a word \(w'\) with $|w'|=j$ such that $w(l) = w(s) \cdot w'$. For  \(l=s\), take \(w'=e\). It follows by the definition of the join operation that
	\[
	\bigvee_{j=0}^{k-1}\bigvee_{|w'|=j} f_{\overline{w(s)w'} }^{-1} \mathcal{U} \succeq \bigvee_{l\in (s+k^*)\cap n^*} f_{\overline{w(l)}}^{-1} \mathcal{U}.
	\]
	Taking the join over all $s \in S$, we obtain that
	\[
	\bigvee_{s \in S} f_{\overline{w(s)}}^{-1} \mathcal{U}^{(k^*)} \;\succeq\; \bigvee_{s \in S} \left( \bigvee_{l\in (s+k^*)\cap n^*} f_{\overline{w(l)}}^{-1} \mathcal{U} \right) \succeq \bigvee_{l \in S^{[k]}} f_{\overline{w(l)}}^{-1} \mathcal{U} = \mathcal{U}_{w, S^{[k]}}.
	\]
	So
	\[
	\mathcal{N}\left(  {\left(\mathcal{U}^{(k^*)}\right)}_{w,S},\mathcal{F} \right) \ge \mathcal{N}(\mathcal{U}_{w, S^{[k]}},\mathcal{F}).
	\]
	It still holds for \(S=\emptyset\). Applying the monotonicity of the logarithm and the linearity of the expectation operators $\frac{1}{m^n}\sum_{|w|=n}$ and $\sum_{S \subset n^*} c_S^n$, we obtain inequality \eqref{ineq:asc-asc}.
	
	Hence, \begin{equation}   \label{eq:asc-h}
		\lim_{k \to \infty} \mathrm{Asc}(\mathcal{U}^{(k^*)}, \mathcal{F}) \ge h_{\text{top}}(\mathcal{U},\mathcal{F}) .\end{equation} Taking the supremum over all finite open covers \( \mathcal{U} \) of \( X \), we obtain \(\mathrm{Asc}(\mathcal{F})=h_{\mathrm{top}}(\mathcal{F})\).
	
	The second equality follows if we take the supremum over all the open covers of \(X\) in Equation \eqref{eq:int-2asc-h}.
	
	\subsubsection{The general case}
	\label{subsubsec:general-coefficients}
	\begin{lemma}
		\label{lem:general-bad-subsets}
		Given \( 0<\varepsilon<1 \), there is \( k(\varepsilon) \) such that for every fixed even $k>k(\varepsilon)$ and all large enough $n>k$,
		\[
		\sum_{S \in \mathcal{B}(n, k, \varepsilon)} c_S^n < \varepsilon.
		\]
	\end{lemma}
	
	Now we extend Theorem \ref{thm:binary-asc-int-entropy} from the special weights \( c_S^n =2^{-n} \) to general systems of coefficients.
	
	\begin{theorem}
		\label{thm:general-asc-int-entropy}
		Let \((X, d)\) be a compact metric space and \(\mathcal{F} = \{f_0, f_1, \dots, f_{m-1}\}\), where \(f_0, f_1, \dots, f_{m-1}\) are continuous surjective maps from \(X\) to \(X\) with \(h_{top}(\mathcal{F})<\infty\). For the general system of coefficients \( c^n_S \),
		\[
		\mathrm{Asc}(\mathcal{F}) = h_{\text{top}}(\mathcal{F}) \text{ , } \mathrm{Int}( \mathcal{F}) = h_{\text{top}}(\mathcal{F}).
		\]
	\end{theorem}
	\begin{proof}
		By Equation \eqref{ineq:asc-asc}, for any $c^n_S$, we have 
		\begin{equation*}\begin{aligned}
				\lim_{n \to \infty} \frac{1}{n} \sum_{S \subset n^*} c^n_S\log \mathcal{N}(\mathcal{U}_{S^{[k]}},n,\mathcal{F})&\le  \lim_{n \to \infty} \frac{1}{n} \sum_{S \subset n^*} c^n_S\log\mathcal{N}((\mathcal{U}^{(k^*)})_S,n,\mathcal{F})\\&=\mathrm{Asc}(\mathcal{U}^{(k^*)},\mathcal{F}).
			\end{aligned}
		\end{equation*}
		For any \( 0 < \varepsilon < 1 \), we can find \( k \) such that for all \( n \) large enough that \( \sum_{S\in \mathcal{B}(n,k,\varepsilon)^c}c^n_S \geq 1 - \varepsilon \),
		\begin{equation}\label{eq6}
			\begin{aligned}
				\frac{1}{n} \sum_{S \subset n^*} c^n_S\log \mathcal{N}(\mathcal{U}_{S^{[k]}},n,\mathcal{F})
				&\geq \sum_{S \in \mathcal{B}^c}  c^n_S\frac{\log \mathcal{N}(\mathcal{U}_{S^{[k]}},n,\mathcal{F})}{n} \\
				&\ge\sum_{S \in \mathcal{B}^c}  c^n_S \bigl(h_{\text{top}}(\mathcal{U},\mathcal{F}) - ( \varepsilon+k/n) \log |\mathcal{U}|\bigr) \\
				&= (1 - \varepsilon) \bigl(h_{\text{top}}( \mathcal{U}, \mathcal{F}) - ( \varepsilon+k/n) \log |\mathcal{U}|\bigr) \\
				&= h_{\text{top}}(\mathcal{U},\mathcal{F}) - \varepsilon h_{\text{top}}(\mathcal{U},\mathcal{F}) - (1 - \varepsilon)( \varepsilon+k/n)\log |\mathcal{U}|.
			\end{aligned}  
		\end{equation}
		Taking the limit as $n\to\infty$ in \eqref{eq6} and using \eqref{ineq:asc-asc}, we obtain
		\[
		\operatorname{Asc}(\mathcal U^{(k^*)},\mathcal F)
		\geq (1-\varepsilon)h_{\mathrm{top}}(\mathcal U,\mathcal F)
		-(1-\varepsilon)\varepsilon\log|\mathcal U|.
		\]
		Since this holds for every finite open cover $\mathcal U$ and every $\varepsilon>0$ after choosing a suitable even $k$, first let $\varepsilon\to0$ and then take the supremum over $\mathcal U$. Thus
		\[
		\operatorname{Asc}(\mathcal F)\geq h_{\mathrm{top}}(\mathcal F).
		\]
		The reverse inequality follows from Proposition~\ref{prop:asc-int-entropy-bound}. This completes the proof.
	\end{proof}
	
	\subsection{Other ways of defining the intricacy and average sample complexity of free semigroup actions}\label{subsec34}
	In this subsection, we will introduce the intricacy and average sample complexity defined by spanning and separated sets.
	
	For $w \in \mathbb{F}_m^+$ with $|w|=n$ and $S\subset n^*$, for $S\ne\emptyset$, define the metric $d_{w,S}$ as below. Set $d_{w,\emptyset}=0$.
	\[
	d_{w,S}(x_1, x_2) = \max_{i\in S} d(f_{\overline{w(i)} }x_1, f_{\overline{w(i)} }x_2).
	\]
	\begin{definition}
		\label{def:spanning-separated-sets}
		Let \( \varepsilon > 0 \). A subset \( E \) of \( X \) is called a \( (w, S, \varepsilon,\mathcal{F}) \)-spanning subset if for all \( x \in X \), there exists \( y \in E \) such that \( d_{w,S}(x, y) < \varepsilon \). The minimal cardinality of a \( (w, S, \varepsilon, \mathcal{F}) \)-spanning subset of \( X \) is denoted by \( B(w, S, \varepsilon, \mathcal{F}) \).
		
		A subset \( F \) of \( X \) is called a \( (w, S, \varepsilon, \mathcal{F}) \)-separated subset if $d_{w,S}(x_1,x_2)\ge\varepsilon$, for all distinct points $x_1,x_2\in F$. The maximal cardinality of a \( (w, S, \varepsilon, \mathcal{F}) \)-separated subset of \( X \) is denoted by \( N(w, S, \varepsilon, \mathcal{F}) \).
	\end{definition}
	Let
	\begin{equation}
		\begin{aligned}
			B(n, S, \varepsilon,\mathcal{F}) &= \frac{1}{m^n} \sum_{|w|=n} B(w, S, \varepsilon,\mathcal{F}), \\
			N(n, S, \varepsilon,\mathcal{F}) &= \frac{1}{m^n} \sum_{|w|=n} N(w, S, \varepsilon,\mathcal{F}).
		\end{aligned}
	\end{equation}
	For each $S\subset n^*$ and \(w\in \mathbb{F}_m^+\) with \(|w|=n\),
	\[
	B(w, S, \varepsilon/2,\mathcal{F}) \ge N(w, S, \varepsilon,\mathcal{F}) \ge B(w, S, \varepsilon,\mathcal{F}),
	\]
	and hence 
	\begin{equation}
		B(n, S, \varepsilon/2,\mathcal{F}) \ge N(n, S,  \varepsilon,\mathcal{F}) \ge B(n, S, \varepsilon,\mathcal{F}).
	\end{equation}
	
	\begin{definition}
		\label{def:metric-intricacy-asc}
		Fix a system of coefficients \(c^n_S\). For each \(\varepsilon > 0\), define the \textit{spn \(\varepsilon\)-topological intricacy} of \(\mathcal{F}\) by
		\[
		\operatorname{Int}_\mathrm{spn}(\varepsilon, \mathcal{F}) = \limsup_{n \to \infty} \frac{1}{n} \sum_{S \subset n^*} c^n_S \log \left( \frac{B(n, S,\varepsilon,\mathcal{F}) B(n, n^*\setminus S, \varepsilon,\mathcal{F})}{B(n, n^*,\varepsilon,\mathcal{F})} \right),
		\]
		the \textit{spn \(\varepsilon\)-topological average sample complexity} of \(\mathcal{F}\) by
		\[
		\operatorname{Asc}_\mathrm{spn}(\varepsilon, \mathcal{F}) = \limsup_{n \to \infty} \frac{1}{n} \sum_{S \subset n^*} c^n_S \log B(n, S,\varepsilon,\mathcal{F}).
		\]
		
		Similarly, define the \textit{sep \(\varepsilon\)-topological intricacy} of \(\mathcal{F}\) by
		\[
		\operatorname{Int}_\mathrm{sep}(\varepsilon, \mathcal{F}) = \limsup_{n \to \infty} \frac{1}{n} \sum_{S \subset n^*} c_S^n \log \left( \frac{N(n, S, \varepsilon,\mathcal{F}) N(n, n^*\setminus S, \varepsilon,\mathcal{F})}{N(n,n^*, \varepsilon,\mathcal{F})} \right),
		\]
		the \textit{sep \(\varepsilon\)-topological average sample complexity} of \(\mathcal{F}\) by
		\[
		\operatorname{Asc}_\mathrm{sep}(\varepsilon, \mathcal{F}) = \limsup_{n \to \infty} \frac{1}{n} \sum_{S \subset n^*} c_S^n \log N(n, S, \varepsilon,\mathcal{F}).
		\]
	\end{definition}
	
	We use different notation for the definitions based on separated sets and those based on spanning sets because, for a given \(\varepsilon\), the two definitions may not be equivalent. However, the corresponding limits as \(\varepsilon \to 0\) and the suprema over finite open covers \(\mathcal{U}\) are the same:
	\[
	\begin{aligned}
		\lim_{\varepsilon\to0}\operatorname{Asc}_{\mathrm{spn}}(\varepsilon,\mathcal F)
		&=\lim_{\varepsilon\to0}\operatorname{Asc}_{\mathrm{sep}}(\varepsilon,\mathcal F)
		=\operatorname{Asc}(\mathcal F),\\
		\lim_{\varepsilon\to 0}\operatorname{Int}_{\mathrm{spn}}(\varepsilon,\mathcal F)
		&=\lim_{\varepsilon\to 0}\operatorname{Int}_{\mathrm{sep}}(\varepsilon,\mathcal F)
		=\operatorname{Int}(\mathcal F).
	\end{aligned}
\]	
	\subsection{Measure-theoretic intricacy and average sample complexity}
	Let $\mu$ be a Borel probability measure on $X$ such that $\mu(f_i^{-1}A)=\mu(A)$ for every Borel set $A$ and every $i\in\{0,\dots,m-1\}$. For \(n\in\mathbb{N}\), \(w\in\mathbb{F}^+_m\) with \(|w|=n\), a finite measurable partition $\alpha$ of $X$ and $S\subset n^*$, define
	\(
	\alpha_{w,S}:=\bigvee_{i\in S}f_{\overline{w(i)}}^{-1}\alpha
	\), \(\alpha_{w,\emptyset}:=\{X\}.
	\)
	We also write
	\(
	\alpha_{w,n}:=\alpha\vee \alpha_{w,n^*}
	=\alpha\vee \bigvee_{i=0}^{n-1}f_{\overline{w(i)}}^{-1}\alpha.
	\)
	The entropy of a finite measurable partition $\alpha$ is denoted by
	\(
	H_\mu(\alpha):=-\sum_{A\in\alpha}\mu(A)\log\mu(A)
	\).
	
	\begin{definition}[Measure-theoretic entropy]
		For a finite measurable partition $\alpha$, define
		\[
		h_\mu(\alpha,\mathcal F)
		:=\lim_{n\to\infty}\frac{1}{n m^n}
		\sum_{|w|=n}H_\mu(\alpha_{w,n}).
		\]
		The limit exists by subadditivity and Fekete’s lemma. Set
		\[
		h_\mu(\mathcal F):=\sup_\alpha h_\mu(\alpha,\mathcal F),
		\]
		where the supremum is taken over all finite measurable partitions of $X$.
	\end{definition}
	
	Now we can define the measure-theoretic intricacy and average sample complexity for free semigroup actions.
	\begin{definition}
		Let $\alpha$ be a finite measurable partition of $X$. For $n\in\mathbb{N}$, the measure-theoretic average sample complexity function of \(\mathcal{F}\) with respect to the partition \(\alpha\) is defined by
		\[
		\mathrm{Asc}_\mu(\alpha,\mathcal F,n)
		:=\frac{1}{m^n}\sum_{|w|=n}
		\sum_{S\subset n^*}c_S^n H_\mu(\alpha_{w,S}).
		\]
		The measure-theoretic intricacy function of \(\mathcal{F}\) with respect to the partition \(\alpha\) is defined by
		\[
		\mathrm{Int}_\mu(\alpha,\mathcal F,n)
		:=\frac{1}{m^n}\sum_{|w|=n}
		\sum_{S\subset n^*}c_S^n
		\bigl[H_\mu(\alpha_{w,S})+H_\mu(\alpha_{w,S^c})-H_\mu(\alpha_{w,n})\bigr].
		\]
	\end{definition}
	
	Similar to the topological case, we can also show that for a system of coefficients \(c^n_S\), as \(n\) to infinity, the limits exist. So we have the following definitions.
	\begin{definition}
		For a finite measurable partition \(\alpha\) of \(X\), the measure-theoretic average sample complexity of $\alpha$ is defined by
		\[
		\operatorname{Asc}_\mu(\alpha,\mathcal F)
		:=\lim_{n\to\infty}\frac{1}{n}\mathrm{Asc}_\mu(\alpha,\mathcal F,n).
		\]
		The measure-theoretic intricacy of $\alpha$ is defined by
		\[
		\operatorname{Int}_\mu(\alpha,\mathcal F)
		:=\lim_{n\to\infty}\frac{1}{n}\mathrm{Int}_\mu(\alpha,\mathcal F,n)=2\operatorname{Asc}_\mu(\alpha,\mathcal F)-h_\mu(\alpha,\mathcal F).
		\]
	\end{definition}
	Similar to the proof of Theorem \ref{thm:general-asc-int-entropy}, we have the following theorem.
	\begin{theorem}\label{thm:free-semigroup-entropy-characterization}
		Let $(c_S^n)$ be a system of coefficients. The suprema below are taken over all finite measurable partitions $\alpha$ of $X$. Then
		\[
		\sup_\alpha\operatorname{Asc}_\mu(\alpha,\mathcal F)
		=\sup_\alpha\operatorname{Int}_\mu(\alpha,\mathcal F)
		=h_\mu(\mathcal F).
		\]
	\end{theorem}
	
	\subsection{Examples of free semigroup actions}
	
	We use the uniform system of coefficients $c_S^n=2^{-n}$ for $n\ge1$ and $S\subset n^*$.
	Let $\mathcal A$ be a finite set endowed with the discrete topology
	and write $r=|\mathcal A|\ge2$. Set\[
	X:=\mathcal A^{\mathbb{F}_m^+}
	\] and equip
	\(
	X
	\)
	with the product topology. Thus, $X$ is a compact metrizable space.
	For $0\leq i\leq m-1$, define
	\[
	(f_i x)(u)=x(iu)
	\text{, }x\in X,\ u\in \mathbb{F}_m^+.
	\]
	These maps are continuous and surjective, and
	$\mathcal F=\{f_0,\ldots,f_{m-1}\}$ generates a free semigroup
	action on $X$. Define
	\[
	\mathcal U_0:=\{[a]:a\in\mathcal A\},
	\]
	where
	\(
	[a]=\{x\in X:x(e)=a\}.
	\)
	
	\begin{proposition}\label{prop:caculation}
		For every $w\in\mathbb F_m^+$ with $|w|=n$ and every
		$S\subset n^*$,
		set $N_w(S):=\mathcal N((\mathcal U_0)_{w,S},\mathcal F)$, where the sampled join is formed from $\mathcal U_0$. Then $N_w(S)=r^{|S|}$.
		Consequently, for the uniform coefficient system $c_S^n=2^{-n}$,
		\[
		\operatorname{Asc}(X,\mathcal U_0,\mathcal F)
		=\frac12\log r
		\text{, }
		h_{\mathrm{top}}(\mathcal{U}_0,\mathcal F)=\log r.
		\]
	\end{proposition}
	
	\begin{proof}
		For every $v,u\in \mathbb{F}_m^+$, the definition of the generators gives
		\[
		(f_v x)(u)=x(\overline v\,u).
		\]
		Hence, for $i\in S$,
		\[
		(f_{\overline{w(i)}}x)(e)
		=x(w(i))
		=x(w_0\cdots w_i).
		\]
		Thus,
		\[
		f_{\overline{w(i)}}^{-1}\mathcal U_0
		=
		\bigl\{
		\{x\in X:x(w(i))=a\}:a\in\mathcal A
		\bigr\}.
		\]
		Therefore, the members of $\mathcal U_{w,S}$
		are precisely the cylinder sets
		\[
		C_a:=
		\{x\in X:x(w(i))=a(i)\text{, }i\in S\}
		\text{, }a\in\mathcal A^S.
		\]
		Each cylinder is nonempty.
		Moreover, these cylinders are pairwise disjoint and cover $X$.
		Hence
		\[
		N_w(S)=r^{|S|}.
		\]
		This also holds for $S=\emptyset$, since
		$\mathcal U_{w,\emptyset}=\{X\}$ and
		$N_w(\emptyset)=1=r^0$.
		Define
		\(
		b_n(\mathcal U_0,\mathcal F)
		:=
		\sum_{S\subset n^*}2^{-n}\log\left(\frac1{m^n}\sum_{|w|=n} N_w(S)\right).
		\)
		We have
		\[
		b_n(\mathcal U_0,\mathcal F)=\frac n2\log r,
		\]
		and therefore
		\[
		\operatorname{Asc}(X,\mathcal U_0,\mathcal F)
		=\lim_{n\to\infty}\frac1n b_n(\mathcal U_0,\mathcal F)
		=\frac12\log r.
		\]
		
		For complete observation $S=n^*$,
		\[
		N_w(n^*)=r^n
		\text{, }\frac1n\log N_w(n^*)=\log r.
		\]
	\end{proof}
	Table~1 lists the values obtained in
	Proposition~3.7 for selected alphabet sizes $r=|\mathcal A|$. With respect to
	the fixed cover $\mathcal U_0$, the average sample
	complexity is one half of the topological entropy, while the intricacy
	is zero. Figure~1 displays the logarithmic
	growth of the entropy and average sample complexity as the alphabet
	size increases.
	
	\begingroup
	\setlength{\intextsep}{8pt plus 2pt minus 2pt}
	\begin{table}[ht]
		\centering
		\captionsetup{justification=centering,singlelinecheck=false}
		\caption{Complexity values relative to the root-coordinate cover
			$\mathcal U_0$ for the full free-semigroup shift.}
		\label{tab:full-shift-fixed-cover}
		\begin{tabular}{c c c c c c}
			\toprule
			$r$ & $N_w(S)$ & $h_{\mathrm{top}}=\log r$
			& $\operatorname{Asc}=\frac12\log r$ & $\operatorname{Int}=2\operatorname{Asc}-h_{\mathrm{top}}$
			& $\operatorname{Asc}/h_{\mathrm{top}}$\\
			\midrule
			2  & $2^{|S|}$  & 0.693 & 0.347 & 0 & 0.500\\
			3  & $3^{|S|}$  & 1.099 & 0.549 & 0 & 0.500\\
			4  & $4^{|S|}$  & 1.386 & 0.693 & 0 & 0.500\\
			5  & $5^{|S|}$  & 1.609 & 0.805 & 0 & 0.500\\
			6  & $6^{|S|}$  & 1.792 & 0.896 & 0 & 0.500\\
			8  & $8^{|S|}$  & 2.079 & 1.040 & 0 & 0.500\\
			10 & $10^{|S|}$ & 2.303 & 1.151 & 0 & 0.500\\
			\bottomrule
		\end{tabular}
	\end{table}
	
	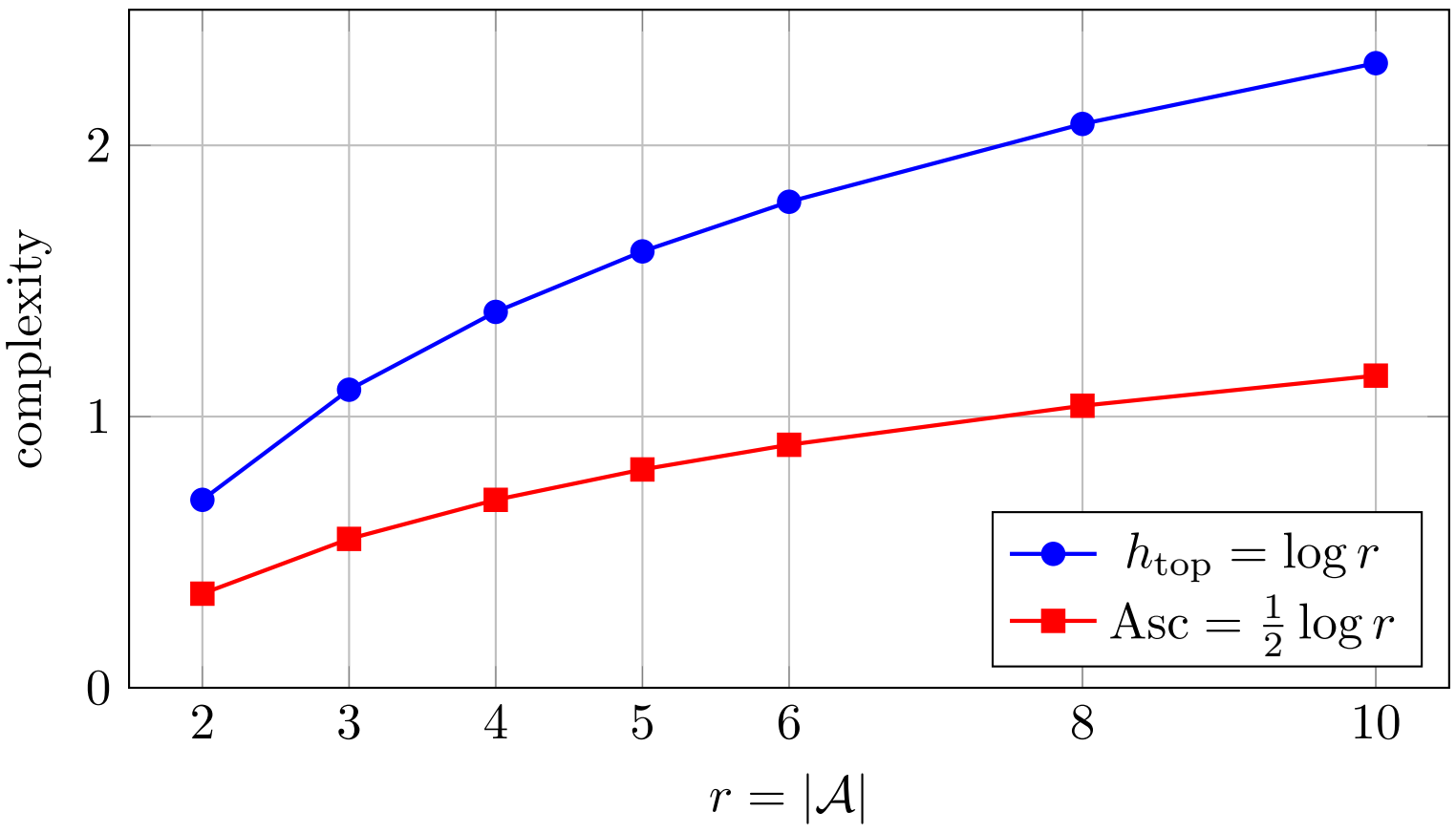
\begin{figure}[ht]\label{fig:full-shift-fixed-cover}
		\centering
		\begin{tikzpicture}
			\begin{axis}[
				width=0.82\textwidth,
				height=0.48\textwidth,
				xlabel={$r=|\mathcal A|$}, ylabel={complexity},
				xmin=1.5, xmax=10.5, ymin=0, ymax=2.5,
				xtick={2,3,4,5,6,8,10},
				legend style={at={(0.98,0.03)},anchor=south east},
				grid=both
				]
				\addplot[blue, thick, mark=*] coordinates
				{(2,0.693) (3,1.099) (4,1.386) (5,1.609) (6,1.792) (8,2.079) (10,2.303)};
				\addlegendentry{$h_{\mathrm{top}}=\log r$}
				\addplot[red, thick, mark=square*] coordinates
				{(2,0.347) (3,0.549) (4,0.693) (5,0.805) (6,0.896) (8,1.040) (10,1.151)};
				\addlegendentry{$\operatorname{Asc}=\frac12\log r$}
			\end{axis}
		\end{tikzpicture}
		\caption{Topological entropy and average sample complexity relative to the root-coordinate cover $\mathcal U_0$ for the full free-semigroup shift.}
	\end{figure}

	\section{The nonlinear pressure of average sample complexity}
	\label{sec:nonlinear-pressure}
	\subsection{Definitions of the non-linear pressure of average sample complexity}
	\label{subsec:nonlinear-pressure-definitions}
	In this subsection, we introduce the non-linear pressure of average sample complexity of free semigroup actions. 
	
	Let $C(X, \mathbb{R})$ be the space of real-valued continuous functions on $X$. For \(n\in\mathbb{N}\), $w=w_0\dots w_{n-1} \in \mathbb{F}_m^+$, \(S\subset n^*\) and $\varphi \in C(X, \mathbb{R})$, we denote $\sum_{i\in S} \varphi(f_{\overline{w(i)} }x)$ by $(S_{w,S} \varphi)(x)$. 
	For a convex function $F:\mathbb R\to\mathbb R$, define
	\[
	\mathcal E_{w,S}^{F,\varphi}(x):=
	\begin{cases}
		|S|F\!\left(\dfrac{(S_{w,S}\varphi)(x)}{|S|}\right),&S\neq\emptyset,\\[6pt]
		0,&S=\emptyset.
	\end{cases}
	\]
	Thus an empty sample has zero energy and contributes the factor $1$.
	\begin{definition}
		\label{def:nonlinear-cover-q}
		Let \(n\in\mathbb{N}\), $w \in \mathbb{F}_m^+$ with \(|w|=n\), \(S\subset n^*\) and $\varphi \in C(X, \mathbb{R})$. Let $\mathcal{U}$ be a finite open cover of $X$ and $F:\mathbb{R}\to \mathbb{R}$ a convex function. Put    
		\[\begin{aligned}
			q_w&(\mathcal{U}, S, F, \varphi, \mathcal{F})\\& =\inf \left\{ \sum_{V \in \mathcal{V}} \inf_{x \in V} \exp\left(\mathcal E_{w,S}^{F,\varphi}(x)\right):\mathcal{V} \text{ is a finite subcover of }\mathcal{U}_{w,S}\right\},
		\end{aligned}
		\] 
		\[
		q_n(\mathcal{U},S, F, \varphi,\mathcal{F} ) = \frac{1}{m^n} \sum_{|w|=n} q_{w}(\mathcal{U}, S ,F, \varphi, \mathcal{F}),
		\]
		and
		\[\begin{aligned}
			p_w&(\mathcal{U},S, F, \varphi, \mathcal{F}) \\&=\inf \left\{ \sum_{V \in \mathcal{V}} \sup_{x \in V} \exp \left(\mathcal E_{w,S}^{F,\varphi}(x)\right): \mathcal{V} \text{ is a finite subcover of }\mathcal{U}_{w, S}\right\}.
		\end{aligned}
		\] 
		\[
		p_n(\mathcal{U},S,F, \varphi,\mathcal{F} ) = \frac{1}{m^n} \sum_{|w|=n} p_{w}(\mathcal{U}, S ,F, \varphi, \mathcal{F}).
		\]
		Clearly, \( q_w(\mathcal{U}, S ,F, \varphi, \mathcal{F}) \leq p_w(\mathcal{U}, S ,F, \varphi, \mathcal{F}) \) and \( q_n(\mathcal{U}, S ,F, \varphi, \mathcal{F}) \leq p_n(\mathcal{U}, S ,F, \varphi, \mathcal{F})\). For $S=\emptyset$, all four quantities equal $1$.
	\end{definition}
	\begin{definition}
		\label{def:nonlinear-pressure-q}
		Let $\mathcal U$ be a finite open cover of $X$, $F:\mathbb R\to\mathbb R$ convex and $\varphi\in C(X,\mathbb R)$. \textit{The non-linear topological pressure of average sample complexity of free semigroup actions} with respect to \(\varphi\) is defined by
		\[
		\mathrm{AscP}(\mathcal{U},F, \varphi, \mathcal{F}) = \limsup_{n\to\infty } \frac{1}{n}\sum_{S\subset n^*}c^n_S\log q_n(\mathcal{U}, S ,F, \varphi, \mathcal{F}).
		\]
		Similarly, we define another non-linear topological pressure of average sample complexity by
		\[
		\operatorname{AscP}'(\mathcal{U},F, \varphi, \mathcal{F}) = \limsup_{n\to\infty } \frac{1}{n}\sum_{S\subset n^*}c^n_S\log p_n(\mathcal{U}, S ,F, \varphi, \mathcal{F}).
		\]
	\end{definition}   
	\begin{remark}
		When $m=1$ and $f=f_0$, these definitions reduce to the two corresponding non-linear topological pressures of average sample complexity for the classical dynamical system $(X, f )$.
	\end{remark}
	Now we define the non-linear pressure of average sample complexity using spanning and separated sets.
	\begin{definition}
		\label{def:nonlinear-cover-p}
		Let $n\ge1$, $w\in\mathbb F_m^+$ with $|w|=n$, $S\subset n^*$, $\varphi\in C(X,\mathbb R)$, and $\varepsilon>0$. Let $F:\mathbb R\to\mathbb R$ be convex. Put
		
		\[\begin{aligned}
			Q_w&(S,F,\varepsilon, \varphi, \mathcal{F})\\& = \inf \left\{ \sum_{x \in E} \exp \left(\mathcal E_{w,S}^{F,\varphi}(x)\right) : E \text{ is a }   (w, S, \varepsilon)\text{-spanning set} \text{ of }X\right\},
		\end{aligned}
		\]
		\[
		Q_n(S,F,\varepsilon, \varphi, \mathcal{F})=\frac{1}{m^n}\sum_{|w|=n}Q_w(S,F, \varepsilon,\varphi, \mathcal{F}),
		\]
		and
		\[\begin{aligned}
			P_w&(S,F, \varepsilon,\varphi, \mathcal{F})\\& = \sup \left\{ \sum_{x \in E} \exp \left(\mathcal E_{w,S}^{F,\varphi}(x)\right) : E \text{ is a } (w,S, \varepsilon)\text{-separated set} \text{ of }  X\right\},
		\end{aligned}
		\]
		\[
		P_n(S,F,\varepsilon, \varphi, \mathcal{F})=\frac{1}{m^n}\sum_{|w|=n} P_w(S,F,\varepsilon, \varphi, \mathcal{F}) .
		\]
	\end{definition}
	\begin{definition}
		\label{def:nonlinear-pressure-p}
		Let $F:\mathbb R\to\mathbb R$ be convex, $\varphi\in C(X,\mathbb R)$ and \(\varepsilon>0\). The \textit{non-linear topological pressure of spn \(\varepsilon\)-average sample complexity} of free semigroup actions with respect to \(\varphi\) is defined by
		\[
		\mathrm{AscP}_{\mathrm{spn}}(F,\varepsilon, \varphi, \mathcal{F}) = \limsup_{n \to \infty} \frac{1}{n} \sum_{S\subset n^*}c^n_S\log Q_n(S,F,\varepsilon, \varphi, \mathcal{F})
		\]
		and  the \textit{non-linear topological pressure of sep \(\varepsilon\)-average sample complexity} is defined by
		\[
		\mathrm{AscP}_{\mathrm{sep}}(F,\varepsilon, \varphi, \mathcal{F}) =\limsup_{n \to \infty} \frac{1}{n} \sum_{S\subset n^*}c^n_S\log P_n(S,F,\varepsilon, \varphi, \mathcal{F}).
		\]
		\( \mathrm{AscP}_{\mathrm{spn}}(F,\varepsilon, \varphi, \mathcal{F})\) and \(\mathrm{AscP}_{\mathrm{sep}}(F,\varepsilon, \varphi, \mathcal{F})\) are nondecreasing as \(\varepsilon\) decreases. In general, for a given \(\varepsilon\), these may not be equal.
	\end{definition}
	\begin{remark}
		When $m=1$ and $f=f_0$, these definitions reduce to the non-linear topological pressures of spn $\varepsilon$-average sample complexity and sep $\varepsilon$-average sample complexity for the classical dynamical system \((X, f)\).
	\end{remark}
	\begin{proposition}
		\label{prop:nonlinear-subadditivity}
		Let \( \mathcal{F}=\{f_0,\dots,f_{m-1}\}\),  \( \varphi \in C(X, \mathbb{R}) \) and \(F:\mathbb{R}\to\mathbb{R}\) convex. Let \( S_1, S_2 \subset n^* \) be disjoint and set \( S = S_1 \cup S_2 \). For each $w\in \mathbb{F}_m^+$ with $|w|=n$ and each finite open cover \( \mathcal{U} \) of \( X \),
		\[
		\log p_w(\mathcal{U},S,F,\varphi, \mathcal{F}) \leq \log p_{w}(\mathcal{U},S_1,F,\varphi, \mathcal{F}) + \log p_{w}(\mathcal{U},S_2,F,\varphi, \mathcal{F}).
		\]
	\end{proposition}
	\begin{proof}
		If \(S_1=\emptyset\) or \(S_2=\emptyset\), the assertion follows from \(p_w(\mathcal{U},\emptyset,F,\varphi, \mathcal{F})=1\). Assume that both sets are nonempty. Let $\mathcal{V}_1$ and $\mathcal{V}_2$ be finite subcovers of $\mathcal{U}_{w, S_1}$ and $\mathcal{U}_{w, S_2}$, respectively. 
		Then $\mathcal V_1\vee\mathcal V_2$ is a finite subcover of $\mathcal U_{w,S}$. For every $x\in X$, we have
		\[
		\frac{1}{|S|} S_{w,S}\varphi(x) = \frac{|S_1|}{|S|} \left( \frac{1}{|S_1|} S_{w,S_1}\varphi(x) \right) + \frac{|S_2|}{|S|} \left( \frac{1}{|S_2|} S_{w,S_2}\varphi(x) \right).
		\]
		Let $\lambda_1 = \frac{|S_1|}{|S|}$ and $\lambda_2 = \frac{|S_2|}{|S|}$. Since $|S_1| + |S_2| = |S|$, we have $\lambda_1, \lambda_2 \ge 0$ and $\lambda_1 + \lambda_2 = 1$. By the convexity of $F$,
		\begin{align*}
			F \left( \frac{1}{|S|} S_{w,S}\varphi(x) \right) &\le \lambda_1 F \left( \frac{1}{|S_1|} S_{w,S_1}\varphi(x) \right) + \lambda_2 F \left( \frac{1}{|S_2|} S_{w,S_2}\varphi(x) \right) \\
			&= \frac{|S_1|}{|S|} F \left( \frac{1}{|S_1|} S_{w,S_1}\varphi(x) \right) + \frac{|S_2|}{|S|} F \left( \frac{1}{|S_2|} S_{w,S_2}\varphi(x) \right).
		\end{align*}
		Then
		\[
		\mathcal E_{w,S}^{F,\varphi}(x)
		\leq \mathcal E_{w,S_1}^{F,\varphi}(x)
		+\mathcal E_{w,S_2}^{F,\varphi}(x).
		\]
		For every nonempty set \(V=V_1\cap V_2\), taking the supremum over $x\in V$, we obtain that
		\begin{align*}
			\sup_{x \in V} \exp\left(\mathcal E_{w,S}^{F,\varphi}(x)\right)
			&\le \left(\sup_{x \in V_1}  \exp\left(\mathcal E_{w,S_1}^{F,\varphi}(x)\right) \right) \cdot\left(\sup_{x\in V_2}\exp\left(\mathcal E_{w,S_2}^{F,\varphi}(x)\right)\right)  .
		\end{align*}
		So
		\begin{align*}
			&\sum_{V \in \mathcal{V}_1\vee \mathcal{V}_2} \sup_{x \in V} \exp\left(\mathcal E_{w,S}^{F,\varphi}(x)\right) \\
			&\leq\left( \sum_{V_1 \in \mathcal{V}_1} \sup_{x \in V_1}\exp\left(\mathcal E_{w,S_1}^{F,\varphi}(x)\right) \right) \cdot \left( \sum_{V_2 \in \mathcal{V}_2} \sup_{x \in V_2}\exp\left(\mathcal E_{w,S_2}^{F,\varphi}(x)\right)  \right).
		\end{align*}
		Taking the infimum over $\mathcal{V}_1$ and $\mathcal{V}_2$, we obtain 
		\[
		p_{w}(\mathcal{U},S,F, \varphi, \mathcal{F}) \le p_{w}(\mathcal{U},S_1,F, \varphi, \mathcal{F}) \cdot p_{w}(\mathcal{U},S_2,F, \varphi, \mathcal{F}),
		\]
		which completes the proof.
	\end{proof}
	\begin{lemma}\label{lem:p-subadditive}
		Let \( \mathcal{F}=\{f_0,\dots,f_{m-1}\}\),  \( \varphi \in C(X, \mathbb{R}) \) and \(F:\mathbb{R}\to\mathbb{R}\) convex. Let \(k,l\ge1\) and \( S = U \cup V\subset(k+l)^* \) where \(U\subset k^*\) and \(V\subset(k+l)^*\setminus k^*\). For every finite open cover \(\mathcal{U}\) of \(X\), we have 
		\[
		\log p_{k+l}(\mathcal{U},S,F,\varphi, \mathcal{F}) \leq \log p_{k}(\mathcal{U},U,F,\varphi, \mathcal{F}) + \log p_{l}(\mathcal{U},V-k,F,\varphi, \mathcal{F}).
		\]
	\end{lemma}
	\begin{proof}
		Fix $w=w_kw_l\in \mathbb{F}_m^+$ with $|w_k|=k$ and \(|w_l|=l\). Let \(\mathcal{V}_1\) be a finite subcover of \(\bigvee_{i\in U }f_{\overline{w(i)} }^{-1}\mathcal{U}\) and \(\mathcal{V}_2\) a finite subcover of \(\bigvee_{i\in V-k}f_{\overline{w(i)}}^{-1}\mathcal{U}\). Then \(\mathcal{V}_1\vee f_{\overline{w_k}}^{-1}\mathcal{V}_2\) is a subcover of \(\bigvee_{i\in S }f_{\overline{w(i)} }^{-1}\mathcal{U}\).
		
		For any \(x\in V=V_1\cap f_{\overline{w_k}}^{-1}V_2\) with \(V_1\in \mathcal{V}_1\) and \(V_2\in \mathcal{V}_2\), if both \(U\) and \(V-k\) are nonempty, we have 
		
		\[
		\frac{1}{|S|} S_{w,S}\varphi(x) = \frac{|U|}{|S|} \left( \frac{1}{|U|} S_{w_k,U}\varphi(x) \right) + \frac{|V-k|}{|S|} \left( \frac{1}{|V-k|} S_{w_l,V-k}\varphi(f_{\overline{w_k} }x) \right).
		\]
		Then 
		\begin{align*}
			&\sum_{V \in \mathcal{V}_1\vee f_{\overline{w_k} }^{-1}\mathcal{V}_2} \sup_{x \in V} \exp\left(\mathcal E_{w,S}^{F,\varphi}(x)\right) \\&\le \left( \sum_{V_1 \in \mathcal{V}_1} \sup_{x \in V_1}\exp\left(\mathcal E_{w_k,U}^{F,\varphi}(x)\right) \right) \cdot \left( \sum_{V_2 \in \mathcal{V}_2} \sup_{x \in V_2}\exp\left(\mathcal E_{w_l,V-k}^{F,\varphi}(x)\right)  \right).
		\end{align*}
		Taking the infimum over all such subcovers $\mathcal{V}_1$ and $\mathcal{V}_2$, we obtain
		\[
		p_{w}(\mathcal{U},S,F, \varphi, \mathcal{F}) \le p_{w_k}(\mathcal{U},U,F, \varphi, \mathcal{F}) \cdot p_{w_l}(\mathcal{U},V-k,F, \varphi, \mathcal{F}).
		\]
		So
		\[
		p_{k+l}(\mathcal{U},S,F, \varphi, \mathcal{F}) \le p_{k}(\mathcal{U},U,F, \varphi, \mathcal{F}) \cdot p_{l}(\mathcal{U},V-k,F, \varphi, \mathcal{F}).
		\]
	\end{proof}
	\begin{theorem}
		\label{thm:nonlinear-cover-limit}
		Let $\varphi\in C(X,\mathbb R)$, $F:\mathbb R\to\mathbb R$ convex and $\mathcal U$ a finite open cover of $X$. Let \(c^n_S\) be a system of coefficients. Then
		\[
		\lim_{n \to \infty} \frac{1}{n}\sum_{S\subset n^*}c^n_S \log p_n(\mathcal{U},S,F,\varphi, \mathcal{F})
		\]
		exists and is equal to \( \inf_{n\ge1} (1/n)\sum_{S\subset n^*}c^n_S \log p_n(\mathcal{U},S,F,\varphi, \mathcal{F}) \).
	\end{theorem}    
	\begin{proof} Define
		\[
		b_n := \sum_{S \subset n^*} c^n_S \log p_n(\mathcal{U},S,F,\varphi, \mathcal{F}).
		\]
		It suffices  to show that \(b_{k+l} \leq b_k + b_l\) for all \(k, l \geq1\).
		
		Let \(S \subset (k+l)^*\) and $U(S) = S \cap k^*, V(S) = S \cap [(k+l)^* \setminus k^*]$. Abbreviate \(U(S) = U\) and \(V(S) = V\). Let \(W=V-k= \{v - k : v \in V\}\subset l^*\). Each word $w$ of length $k+l$ can be written as $w=w_kw_l$, where $|w_k|=k$ and $|w_l|=l$. By Lemma \ref{lem:p-subadditive}, we have \(
		\log p_{k+l}(\mathcal{U},S,F,\varphi, \mathcal{F}) \leq \log p_{k}(\mathcal{U},U,F,\varphi, \mathcal{F}) + \log p_{l}(\mathcal{U},W,F,\varphi, \mathcal{F}).
		\)
		Then for all $ k, l\ge1$,
		\[
		\begin{aligned}
			b_{k+l} &= \sum_{S \subset (k+l)^*} \int_{[0,1]} x^{|S|}(1-x)^{k+l-|S|} \lambda_c(dx) \log  p_{k+l}(\mathcal{U},S,F,\varphi, \mathcal{F})\\
			&= \int_{[0,1]} \sum_{S \subset (k+l)^*} x^{|S|}(1-x)^{k+l-|S|} \log  p_{k+l}(\mathcal{U},S,F,\varphi, \mathcal{F}) \lambda_c(dx) \\
			&\le \sum_{U \subset k^*} \int_{[0,1]} x^{|U|}(1-x)^{k-|U|} \lambda_c(dx) \log  p_{k}(\mathcal{U},U,F,\varphi, \mathcal{F}) +\\& \sum_{W \subset l^*} \int_{[0,1]} x^{|W|}(1-x)^{l-|W|} \lambda_c(dx) \log  p_{l}(\mathcal{U},W,F,\varphi, \mathcal{F}) = b_k + b_l.
		\end{aligned}
		\] 
		By Lemma 2.1, the normalized sequence converges, and its limit is $\operatorname{AscP}^{\prime}(\mathcal U,F,\varphi,\mathcal F)$, which equals \( \inf_n (1/n)\sum_{S\subset n^*}c^n_S \log p_n(\mathcal{U},S,F,\varphi, \mathcal{F}) \).
	\end{proof}
	
	\subsection{Properties of the pressure of the average sample complexity} 
	\label{subsec:pressure-relationships}
	We shall show some properties of the pressure of the average sample complexity of free semigroup actions.
	\begin{proposition}
		\label{prop:pressure-comparison}
		Let \(n\in\mathbb{N}\), \( \mathcal{F}=\{f_0,\dots,f_{m-1}\} \), \( \varphi \in C(X, \mathbb{R}) \) and \( S \subset n^* \). Let $F:\mathbb{R}\to\mathbb{R}$ be a convex continuous function.
		\begin{itemize}
			\item[\textup{(1)}] If \( \mathcal{U} \) is a finite open cover of \( X \) with Lebesgue number \( \delta \), then \( q_n(\mathcal{U}, S, F, \varphi, \mathcal{F}) \leq Q_n(S, F, \delta/2,\varphi, \mathcal{F}) \leq P_n(S, F, \delta/2,\varphi, \mathcal{F}) \).
			\item[\textup{(2)}] If \( \varepsilon > 0 \) and \( \mathcal{U} \) is a finite open cover of \( X \) such that \( \mathrm{diam}(\mathcal{U}) \leq \varepsilon \), then \( Q_n(S, F, \varepsilon ,\varphi,\mathcal{F}) \leq P_n(S, F, \varepsilon,\varphi, \mathcal{F}) \leq p_n(\mathcal{U}, S, F, \varphi, \mathcal{F}) \).
		\end{itemize}
	\end{proposition}
	\begin{proof}
		Let $S\subset n^*$ and \(\varepsilon>0\). By Definition \ref{def:nonlinear-cover-p}, \(  Q_n(S, F, \varepsilon,\varphi, \mathcal{F}) \leq P_n(S, F, \varepsilon,\varphi, \mathcal{F}) \) for all \(\varepsilon > 0\).
		
		(1) Fix \( w \in \mathbb{F}_m^+ \) with \(|w|=n\), and let \( E \) be a \((w, S,\delta/2, \mathcal{F})\)-spanning set. Then
		\[
		X = \bigcup_{x \in E} V_x\text{, }V_x=\bigcap_{i\in S} f_{\overline{w(i)}}^{-1} B \left( f_{\overline{w(i)}}( x), \frac{\delta}{2} \right).
		\]
		Since each \(B(f_{\overline{w(i)}} (x),\delta/2)\) is a subset of a member of \(\mathcal{U}\), we have
		\[
		q_w(\mathcal{U}, S, F, \varphi, \mathcal{F}) \leq \sum_{x \in E} \exp \left(\mathcal E_{w,S}^{F,\varphi}(x)\right).
		\]
		Then \( q_w(\mathcal{U}, S, F, \varphi, \mathcal{F}) \leq Q_w(S, F, \delta/2,\varphi, \mathcal{F} ) \). Taking the infimum over \(E\) and then averaging over all words of length \(n\) gives
		\[
		q_n(\mathcal{U}, S, F, \varphi, \mathcal{F}) \leq Q_n \left( S, F, \delta/2,\varphi, \mathcal{F} \right).
		\]
		
		(2) Fix \( w \in \mathbb{F}_m^+ \) with \(|w|=n\), and let \( A \) be a \((w, S,\varepsilon,\mathcal{F})\)-separated subset of \( X \). Since \(\mathcal{U}\) is an open cover with \(\operatorname{diam}(\mathcal{U}) \leq \varepsilon\), every member of \(\mathcal{U}_{w,S}\) contains at most one element of \( A\). We have
		\[
		\sum_{x \in A} \exp \left(\mathcal E_{w,S}^{F,\varphi}(x)\right) \leq p_w(\mathcal{U}, S, F, \varphi, \mathcal{F}).
		\]
		Then
		\(
		P_w(S, F, \varepsilon,\varphi, \mathcal{F} ) \leq p_w(\mathcal{U}, S, F, \varphi, \mathcal{F}).
		\)
		Averaging over all words of length \(n\) proves
		\(
		P_n(S, F, \varepsilon,\varphi, \mathcal{F} ) \leq p_n(\mathcal{U}, S, F, \varphi, \mathcal{F}).
		\)
	\end{proof}
	
	\begin{theorem}
		\label{thm:ascp-equivalences}
		Let \( \mathcal{F}=\{f_0,\dots,f_{m-1}\} \), \( \varphi \in C(X, \mathbb{R}) \) and \(c^n_S \) a system of coefficients. Let $F:\mathbb{R}\to\mathbb{R}$ be convex. The following  quantities are equal to \( \displaystyle \lim_{\varepsilon \to 0^+} \operatorname{AscP}_{\mathrm{sep}}(F,\varepsilon,\varphi, \mathcal{F}) \):
		\begin{itemize}
			\item[\textup{(1)}] \(
			\lim_{\delta \to 0^+} \sup _{\mathcal{U}} \{ \operatorname{AscP}'( \mathcal{U},F,\varphi,\mathcal{F}) : \mathrm{diam}(\mathcal{U}) \leq \delta \}.
			\)
			\item[\textup{(2)}] \(
			\lim_{\delta \to 0^+} \sup_{\mathcal{U}} \left\{ \liminf_{n \to \infty} \frac{1}{n} \sum_{S \subset n^*} c_S^n \log q_n(\mathcal{U},S,F,\varphi,\mathcal{F}) : \mathrm{diam}(\mathcal{U}) \leq \delta \right\}.
			\)
			\item[\textup{(3)}] \( \lim_{\delta \to 0^+} \sup_{\mathcal{U}} \{ \operatorname{AscP}(\mathcal{U},F,\varphi,\mathcal{F}) : \mathrm{diam}(\mathcal{U}) \leq \delta \}.
			\)
			\item [\textup{(4)}]\(
			\sup_{\mathcal{U}} \operatorname{AscP}(\mathcal{U},F,\varphi,\mathcal{F}).
			\)
		\end{itemize}
	\end{theorem}
	\begin{proof}
		(1) Given \( \delta > 0 \), for any open cover \( \mathcal{U} \) of \( X \) with \( \mathrm{diam}(\mathcal{U}) \leq \delta \), \( P_n(S,F,\delta,\varphi,\mathcal{F}) \leq p_n(\mathcal{U},S,F,\varphi,\mathcal{F}) \) by Proposition \ref{prop:pressure-comparison} (2). Thus \( \operatorname{AscP}_{\mathrm{sep}}(F,\delta,\varphi,\mathcal{F}) \leq \sup_{\mathcal{U}} \{\operatorname{AscP}'(\mathcal{U},F,\varphi,\mathcal{F}) : \mathrm{diam}(\mathcal{U}) \leq \delta\} \).
		
		Conversely, fix a finite open cover \( \mathcal{U} \) with Lebesgue number \( \delta \). Fix \( n \) and \( S \subset n^* \). Then by Proposition \ref{prop:pressure-comparison} (1), \( q_n(\mathcal{U},S,F,\varphi,\mathcal{F}) \leq P_n(S,F,\delta/2,\varphi,\mathcal{F}) \). Put $I=[\min_X\varphi,\max_X\varphi]$. Since $F$ is convex on $\mathbb R$, its restriction to $I$ is Lipschitz; fix a Lipschitz constant $L_I$. Let
		\[
		\tau_{\mathcal{U}} =L_I\cdot \sup\{|\varphi(x) - \varphi(y)| : d(x, y) \leq \mathrm{diam}(\mathcal{U})\}.
		\]
		If $V\in\mathcal U_{w,S}$ and $x,y\in V$, then
		\[
		\left|\mathcal E_{w,S}^{F,\varphi}(x)
		-\mathcal E_{w,S}^{F,\varphi}(y)\right|
		\leq |S|\tau_{\mathcal U}.
		\]
		Then
		\[ q_n(\mathcal{U},S,F,\varphi,\mathcal{F}) \leq p_n(\mathcal{U},S,F,\varphi,\mathcal{F}) \leq e^{|S|\tau_{\mathcal{U}}} q_n(\mathcal{U},S,F,\varphi,\mathcal{F}) \] for all open covers \( \mathcal{U} \) of \( X \).
		Hence,
		\begin{equation}\label{ineq:p-P}
			p_n(\mathcal{U},S,F,\varphi,\mathcal{F}) \leq e^{|S|\tau_{\mathcal{U}}} P_n(S,F,\delta/2,\varphi,\mathcal{F}).
		\end{equation}
		This implies
		\[
		\log p_n(\mathcal{U},S,F,\varphi,\mathcal{F}) \leq |S|\tau_{\mathcal{U}} + \log P_n(S,F,\delta/2,\varphi,\mathcal{F}).\]
		Therefore,
		\begin{equation}\label{ineq:ascp'-ascpsep}
			\operatorname{AscP}'(\mathcal{U},F,\varphi,\mathcal{F}) \leq \frac{\tau_{\mathcal{U}}}{2} + \operatorname{AscP}_{\mathrm{sep}}(F,\delta/2,\varphi,\mathcal{F}).
		\end{equation}
		Since $\sup_{\operatorname{diam}(\mathcal U)\le\delta}\tau_{\mathcal U}\to0$ as $\delta\downarrow0$,
		\begin{equation}  \label{ineq:ascp'-ascpsep}
			\lim_{\delta \to 0^+} \sup_{\mathcal{U}} \{\operatorname{AscP}'(\mathcal{U},F,\varphi,\mathcal{F}) : \mathrm{diam}(\mathcal{U}) \leq \delta\} \leq \lim_{\delta  \to 0^+} \operatorname{AscP}_{\mathrm{sep}}(F,\delta ,\varphi,\mathcal{F}).
		\end{equation}
		(2) and (3) We know that
		\begin{equation}\label{ineq:p-q-p}
			e^{-|S|\tau_{\mathcal{U}}} p_n(\mathcal{U},S,F,\varphi,\mathcal{F}) \leq q_n(\mathcal{U},S,F,\varphi,\mathcal{F}) \leq p_n(\mathcal{U},S,F,\varphi,\mathcal{F}).
		\end{equation}
		Therefore,
		$$
		\begin{aligned}
			-\frac{\tau_{\mathcal{U}}}{2} + \operatorname{AscP}'(\mathcal{U},F,\varphi,\mathcal{F}) &\leq \liminf_{n \to \infty} \frac{1}{n} \sum_{S \subset n^*} c^n_S \log q_n(\mathcal{U},S,F,\varphi,\mathcal{F})\\
			&\leq \limsup_{n \to \infty} \frac{1}{n} \sum_{S \subset n^*} c^n_S \log q_n(\mathcal{U},S,F,\varphi,\mathcal{F})\\
			&\leq \operatorname{AscP}'(\mathcal{U},F,\varphi,\mathcal{F}).
		\end{aligned}
		$$
		
		Thus, using (1) above,
		\[
		\begin{aligned}
			&\lim_{\varepsilon \to 0^+} \operatorname{AscP}_\mathrm{sep}(F,\varepsilon,\varphi,\mathcal{F})
			\\&= \lim_{\delta \to 0^+} \sup_{\mathcal{U}} \{\operatorname{AscP}'(\mathcal{U},F,\varphi,\mathcal{F}) : \mathrm{diam}(\mathcal{U}) \leq \delta\} \\
			&= \lim_{\delta \to 0^+} \sup_{\mathcal{U}} \left\{\liminf_{n \to \infty} \frac{1}{n} \sum_{S \subset n^*} c^n_S \log q_n(\mathcal{U},S,F,\varphi,\mathcal{F}) : \mathrm{diam}(\mathcal{U}) \leq \delta\right\} \\
			&= \lim_{\delta \to 0^+} \sup_{\mathcal{U}} \left\{\limsup_{n \to \infty} \frac{1}{n} \sum_{S \subset n^*} c^n_S \log q_n(\mathcal{U},S,F,\varphi,\mathcal{F}) : \mathrm{diam}(\mathcal{U}) \leq \delta\right\}.
		\end{aligned}
		\]
		
		(4) Let \(\mathcal{U}\) be a finite open cover of \(X\) with Lebesgue number \(2\varepsilon\). Then \(q_n(\mathcal{U},S,F,\varphi,\mathcal{F}) \leq Q_n(S,F,\varepsilon,\varphi,\mathcal{F})\) by Proposition \ref{prop:pressure-comparison} (1), so
		\[
		\begin{aligned}
			&\operatorname{AscP}(\mathcal{U},F,\varphi,\mathcal{F})
			\leq \operatorname{AscP}_{\mathrm{spn}}(F,\varepsilon,\varphi,\mathcal{F})\leq \operatorname{AscP}_{\mathrm{sep}}(F,\varepsilon,\varphi,\mathcal{F})\\&\leq \lim_{\varepsilon \to 0^+} \operatorname{AscP}_{\mathrm{sep}}(F,\varepsilon,\varphi,\mathcal{F}) \\
			&= \lim_{\delta \to 0^+} \sup_{\mathcal{U}} \{\operatorname{AscP}(\mathcal{U},F,\varphi,\mathcal{F}) : \mathrm{diam}(\mathcal{U}) \leq \delta\} \quad  \leq \sup_{\mathcal{U}} \operatorname{AscP}(\mathcal{U},F,\varphi,\mathcal{F}).
		\end{aligned}
		\]
	\end{proof}
	
	\section{Open Question}
	\label{sec:open-question}
	
	A natural question concerns the relationship between nonlinear
	topological pressure and nonlinear average sample pressure for free
	semigroup actions. Can one formulate a nonlinear average sample pressure
	$\operatorname{AscP}(F,\varphi,\mathcal F)$ such that
	\[
	\operatorname{AscP}(F,\varphi,\mathcal F)
	=P(F,\varphi,\mathcal F),
	\]
	where $P(F,\varphi,\mathcal F)$ denotes the nonlinear topological
	pressure associated with the action $\mathcal F$, the potential
	$\varphi$, and the nonlinear function $F$?
	
	\section*{\textit{Acknowledgments}}%
	\label{sec:acknowledgments}
	The authors would like to thank the anonymous referees for their valuable comments and suggestions.
	\section*{\textit{Conflict of interests}}%
	\label{sec:conflict-interests}
	On behalf of all authors, the corresponding author states that there is no conflict of interests.

\end{document}